\documentclass[11pt,a4paper,reqno]{amsart}
\usepackage[T1]{fontenc}
\usepackage{lmodern}
\usepackage[hmargin=25.5mm,vmargin=19mm,headheight=14pt]{geometry}
\usepackage{amssymb}
\usepackage[hidelinks]{hyperref}
\hypersetup{pdftitle={The price of approximating n functions in H-infinity of the disc by finite-rank operators},
  pdfauthor={Rados\l aw Szwedek},
  pdfsubject={Square-summable gains, a simultaneous Brownian estimate and failure of compact approximation},
  pdfkeywords={Hardy space, compact approximation property, finite-rank operators, holomorphic martingales}}

\newcommand{\D}{\mathbb D}
\newcommand{\T}{\mathbb T}
\newcommand{\C}{\mathbb C}
\newcommand{\R}{\mathbb R}
\newcommand{\Z}{\mathbb Z}
\newcommand{\E}{\mathbb E}
\newcommand{\Prob}{\mathbb P}
\newcommand{\HH}{\mathcal H}
\newcommand{\FF}{\mathcal F}
\newcommand{\B}{\mathcal B}
\newcommand{\ov}{\overline}
\newcommand{\bp}{\bar\partial}
\newcommand{\eps}{\varepsilon}
\newcommand{\ind}{\mathbf 1}
\newcommand{\norm}[1]{\lVert #1\rVert}
\newcommand{\op}{\mathrm{op}}
\newcommand{\rank}{\operatorname{rank}}
\newcommand{\Lip}{\operatorname{Lip}}
\newcommand{\dm}{\,dm}
\newcommand{\dt}{\,dt}

\newtheorem{theorem}{Theorem}
\newtheorem{proposition}[theorem]{Proposition}
\newtheorem{lemma}[theorem]{Lemma}
\newtheorem{corollary}[theorem]{Corollary}

\allowdisplaybreaks[1]
\title[The price of approximation in $H^\infty(\D)$]{The price of approximating $n$ functions\\
in $H^\infty(\D)$ by finite-rank operators}
\author{Rados\l aw Szwedek}
\address{Faculty of Mathematics and Computer Science,\newline
\hspace*{\parindent}Adam Mickiewicz University in Pozna\'n, Poland}
\date{22 December 2026; revised 31 December 2026}
\subjclass[2020]{Primary 46B28; Secondary 30H05, 30H10, 41A46, 46B70, 60G44}
\keywords{Approximation property, compact approximation property, bounded
approximation property, Hardy space, holomorphic martingale, $n$-widths}

\begin{document}
\begin{abstract}
We construct a sequence $(u_j)$ in $H^\infty(\D)$ isometric to the
unit vector basis of $\ell^1$. Approximating the first $n$ functions
to error $0\le\eps<1$ costs $(1-\eps)\sqrt n$ in operator norm up to
absolute factors, with no cap on the finite rank. More generally, put
$G_j(T)=\sup_{\norm x\le1,\,t\ge0}(t-\norm{Tx-tu_j})_+$.
For every operator-norm limit $T$ of finite-rank maps we prove
$\norm{G(T)}_2\le C\norm T$. Every nonnegative $\ell^2$ sequence
occurs as $G(T)$ at a cost at most its $\ell^2$ norm. For finite
support the least possible rank is the size of the support.
The lower bound uses a simultaneous
Brownian estimate for holomorphic martingales. For each $0<c<1$ we
also construct a norm-compact subset of the unit ball on which every
weakly compact operator misses the identity by at least $c$. A compactness
argument applied to Liu and Shen's construction already rules out
compact approximation.
\end{abstract}
\maketitle

\section{Introduction}

How large must the norm of a finite-rank operator be if it fixes
$n$ prescribed functions in $X=H^\infty(\D)$? Here $\D$ is the unit disc
and $X$ has the supremum norm. Kadets--Snobar \cite{KS} give the upper
bound $\sqrt n$ by projecting onto the span. We show that this order
is sharp even if the operator may have arbitrarily large finite rank
and may move each function by half its norm. One sequence of unit
vectors works for every $n$. Theorem~\ref{main} gives the cost even
when the allowed error varies from function to function.

The distinction between a list and a compact set matters.
To approximate the identity on a compact subset $K$ of a Banach space,
one might project onto the span of a finite $\delta$-net in $K$.
Such a projection $P$ fixes the net, so
\[
 \sup_{x\in K}\,\norm{Px-x}\le(1+\norm P)\delta .
\]
The difficulty is that $P$ depends on the net. Nothing in the argument
ensures that $\delta\norm P$ tends to zero with $\delta$.

The \emph{approximation property} (AP) asks for uniform approximation
of the identity on each norm-compact set by finite-rank operators.
A common bound on their norms gives the \emph{bounded} approximation
property (BAP). Allowing arbitrary compact operators, with no bound on
their norms, gives the \emph{compact} approximation property (CAP).
Operators are bounded and linear, scalars complex unless specified.

Lindenstrauss \cite[Question~7]{Li} asked whether $X$ has the AP.
Liu and Shen \cite{LS} answered no. Failure of the AP alone leaves
room for the CAP, as Willis's example \cite{W} shows. The particular
construction in \cite{LS} gives more: a compactness argument applied
to their tree averages already rules out the CAP. We give this
deduction in \S\ref{sec:compact}. Our two constructions there give
explicit witnesses against all weakly compact operators and a rate
for the tests on finite-rank operators. Write $B_E$ for the closed
unit ball of $E$.

\begin{theorem}\label{compact}
For each $0<c<1$ there is a norm-compact $K\subset B_X$ such that
\[
 \sup_{f\in K}\norm{Tf-f}_\infty\ge c
 \qquad(T\text{ weakly compact}).
\]
The same bound holds for every $T$ that can be approximated uniformly
on this $K$ by weakly compact operators.
In particular, $X$ fails the compact approximation property.
\end{theorem}

The second assertion follows by the triangle inequality. The class
of maps it covers is closed under addition. It includes every map
$BA$ factoring through a space $Y$ in which weakly compact operators
approximate the identity on compact sets, in particular any space
with the CAP. Indeed, approximate the identity on $A(K)$ by $S$ and
use $BSA$. The error is multiplied by at most $\norm B$.

The zero operator misses by at most one. To obtain every smaller gap
it suffices to rule out approximation on compact sets: any fixed gain
over zero can be repeated. If an operator ideal
achieves error $\delta\in(0,1)$ on every compact subset of the ball,
choose $T_1$ for $K$, $T_2$ for $\delta^{-1}(I-T_1)K$, and so on.
Then $I-(I-T_k)\cdots(I-T_1)$ belongs to the ideal and has error at
most $\delta^k$ on $K$. Section~\ref{sec:compact} gives the bounds
$(J-2)/(J+2)$ and $(J-1)/(J+2)$ directly for each integer $J\ge4$,
possibly on different sets. At $J=64$ both exceed the constant
$62/67$ of Theorem~1 in the first version.

At the qualitative level, Bourgain's Dunford--Pettis theorem for $X$
\cite[p.~43]{Bo} makes the CAP equivalent to approximation by weakly compact
operators on norm-compact sets. Indeed, products of two weakly compact
operators on $X$ are compact. Approximate first on $K$ by $S$, then
on $S(K)$ by $T$, each to error $\eps/2$. The product $TS$ has error
at most $\eps$ on $K$. Together with the iteration above, this gives
the existence of a witness in $B_X$ for each gap below one as soon
as the CAP fails. Section~\ref{sec:compact} constructs the sets directly
and gives the finite-rank estimate \eqref{rate}. Both proofs use
disjoint supports. Neither uses Bourgain's theorem or the tree
averages and estimate~(6) of \cite{LS}.

\smallskip
\noindent\textit{The cost of a finite list.}
Write $\FF(X)$ for the finite-rank operators, $\ov{\FF(X)}$ for their
operator-norm closure and $s_+=\max(s,0)$. Given unit vectors $u_j$,
measure how much the image of the unit ball can improve on zero:
\[
 G_j(T)=\sup_{x\in B_X,\,t\ge0}\big(t-\norm{Tx-tu_j}\big)_+ .
\]
Both $x$ and $t$ may depend on $j$. The triangle inequality gives
$0\le G_j(T)\le\norm T$.
The constants $C_1,C_2$ and those implicit in $\lesssim,\asymp$ are absolute.

\begin{theorem}\leavevmode\label{main}
There is a sequence $(u_j)$ in $X$, isometric to the unit vector basis
of $\ell^1$, such that $\norm{G(T)}_2\le C_1\norm T$ for every
$T\in\ov{\FF(X)}$. Conversely, for each nonnegative $\alpha\in\ell^2$
there is a $T\in\ov{\FF(X)}$ with $G(T)=\alpha$, $Tu_j=\alpha_j u_j$
and $\norm T\le\norm\alpha_2$. For finitely supported $\alpha$ the
least rank of a map with $G(T)=\alpha$ is the size of the support,
attained with this norm bound.

In particular, taking $x=u_j$ and $t=1$ gives
\begin{equation}\label{profile}
 \left(\sum_{j\ge1}(1-\norm{Tu_j-u_j})_+^2\right)^{1/2}\le C_1\norm T .
\end{equation}
Thus for $n\ge1$ and $0\le\eps<1$,
\[
 \frac{(1-\eps)\sqrt n}{C_1}\le
 \inf\big\{\norm T:T\in\FF(X),\
               \max_{j\le n}\norm{Tu_j-u_j}\le\eps\big\}
       \le(1-\eps)\sqrt n .
\]
\end{theorem}

For each $j$ with $\alpha_j\le1$ the same operator realises $\alpha_j$ as the
gain $(1-\norm{Tu_j-u_j})_+$ at the prescribed input. The exponent
$2$ is sharp: $n$ unit gains cost at most $\sqrt n$, ruling out every
$0<p<2$. Taking $\eps=1/2$ rules out the BAP.
Whether \eqref{profile} holds for compact $T$ remains open.

For $n\ge1$, let $M_n$ be the infimum of all $M$ such that every
$n$-dimensional subspace of $X$ is fixed pointwise by some finite-rank
operator of norm at most $M$. The operator may depend on the subspace,
and there is no cap on its rank. Kadets--Snobar \cite{KS} give the
upper bound and Theorem~\ref{main} gives the lower bound in
$\sqrt n/C_1\le M_n\le\sqrt n$. Indeed, the span of $u_1,\ldots,u_n$
has dimension $n$, and fixing it costs at least $\sqrt n/C_1$ by
\eqref{profile}, since the first $n$ gains are all one.

For projections the image estimate gives a lower bound on \emph{every}
copy of $\ell^1_n$ in $X$. Suppose $x_1,\ldots,x_n\in B_X$ satisfy
$\sum|a_i|\le K\norm{\sum a_ix_i}$ for all scalars, with $K>0$.
Then any projection $P$ onto their span has
$\norm P\ge\sqrt n/(C_1K)$. Indeed, the map $V:x_i\mapsto u_i$ on
the span has norm at most $K$. Taking $x=x_j$ and $t=1$ gives
$G_j(VP)\ge1$ for $j\le n$.

\smallskip
\noindent\textit{How the proofs fit together.}
One might try to deduce Theorem~\ref{compact} by shrinking the $u_j$
to zero. But a finite-rank operator can fix any initial segment
and annihilate the entire tail. However steep the price, every
positive accuracy is for sale.

The proofs meet earlier, in a question about cancellation. If a
polynomial in $t$ has only strictly positive powers, its circle mean
vanishes even after multiplication by a function analytic on the closed
disc. In \S\ref{sec:test} we exploit this freedom to correct a random
walk. The correction makes the joint action of $n$ tests small while
each test still detects a single vector. The hard estimate, proved in
\S\S\ref{sec:kernel}--\ref{sec:cov}, bounds $n$ Brownian correlations
independently of $n$ when one contraction produces all the holomorphic
martingales.

In \S\ref{sec:compact} the correction does a second job before we
average it away. Following Liu and Shen \cite{LS}, we give the same
integral two descriptions. One uses a compact family of functions,
so the integral tests approximation on a single compact set. The other
uses functions on disjoint supports, so weak compactness forces the
integral to tend to zero. The identity still sees the diagonal.

For a proof of Theorem~\ref{compact} without Brownian motion, read the
\hyperref[cutoffs]{cut-offs} in \S\ref{sec:test}, then
\hyperref[stopping]{``Stopping at the first mismatch''} in \S\ref{sec:compact}
through the statement of Lemma~\ref{rule}. Use the
\hyperref[perms]{permutation rule} on p.~\pageref{perms} in place of its proof.
Return to \hyperref[rowclocks]{``Two clocks''} and read through
\hyperref[weakgap]{``Who cannot see the diagonal''}.

Section~\ref{sec:other} follows the two estimates into other function
spaces, nonlinear approximation and complex interpolation. For instance,
we find a null sequence and a compact box containing it with comparable
costs for linear operators. Lipschitz maps of finite-dimensional range
distinguish the two: disjoint tents suffice on the points, whereas
opposite faces of the box restore the linear lower bound.
For a Fourier couple where compactness interpolates, we determine the
order of the cost of fixing a finite list. On one compact set even
unrestricted endpoint norms do not suffice for uniform approximation
by couple maps of finite rank at the first end.

Throughout, $A=A(\D)$ denotes the disc algebra and $m$ Haar probability
on $\T$. We write $x\cdot y=\sum_i x_i y_i$ and
$\langle x,y\rangle=x\cdot\bar y$.

\section{From one sequence to one Brownian test}\label{sec:test}

\subsection*{The upper bound in Theorem~\ref{main}}
Start with any isometric copy of the $\ell^1$ basis in a Banach space
$X$. Take independent uniform signs $\theta_1,\ldots,\theta_m$ and
put $\theta_j=0$ afterwards. By Hahn--Banach choose
$\ell_\theta\in B_{X^*}$ with $\ell_\theta(u_j)=\theta_j$.
The coefficients $g_j^{(m)}(f)=\E_\theta[\theta_j\ell_\theta(f)]$
have squared sum at most $\norm f^2$ by Bessel's inequality. Take
pointwise limits along one free ultrafilter on $m$. The resulting
functionals satisfy $g_j(u_i)=\delta_{ij}$ and
$\sum_j|g_j(f)|^2\le\norm f^2$, by passing to the limit in finite sums.
For every nonnegative $\alpha\in\ell^2$ use the same functionals:
\[
 T_\alpha f=\sum_j\alpha_jg_j(f)u_j,
 \qquad T_\alpha u_j=\alpha_j u_j,\qquad
 \norm{T_\alpha}\le\norm\alpha_2 .
\]
Cauchy--Schwarz gives the norm bound on every finite sum, hence
convergence in operator norm by the same estimate on tails.
For $f\in B_X$, applying $g_j$ gives
$\norm{T_\alpha f-tu_j}\ge|t-\alpha_jg_j(f)|\ge t-\alpha_j$.
Equality in the gain follows by taking $f=u_j$, $t=\alpha_j$.
For the upper price take $\alpha_j=1-\eps$ for $j\le n$ and zero
afterwards. We call $T_\alpha$ the \emph{sign operator}.

In fact every positive gain needs a separate dimension. Choose
$x_j,t_j$ with $\norm{Tx_j-t_ju_j}<t_j$ on any finite set of such
indices. A nontrivial relation $\sum c_jTx_j=0$ would give
\[
 \sum|c_j|t_j=\Big\|\sum c_j(t_ju_j-Tx_j)\Big\|<\sum|c_j|t_j .
\]
This proves the rank assertion. The lower bound on the norm depends
on where we put the copy.

There is an abstract precedent for the lower bound. Pisier
\cite[Theorem~3.2 and Remarks~3.4, 3.6]{Pis} studied spaces in which
the $2$-summing norm of finite-rank endomorphisms is controlled by
the operator norm. On any isometric $\ell^1$ sequence the left side
of \eqref{profile} is bounded by any $2$-summing bound $P$ for $T$,
in particular by $\pi_2(T)$ when $T$ is $2$-summing.
Indeed, take $a_j=(1-\norm{Tu_j-u_j})_+$ on $F=\{1,\ldots,n\}$ and put
$v_\theta=\sum_{j\in F}\theta_j a_j u_j$. The isometry and the
triangle inequality give $\norm{Tv_\theta}\ge\sum_{j\in F}a_j^2$.
For $\ell\in B_{X^*}$, orthogonality gives
$\E_\theta|\ell(v_\theta)|^2\le\sum_{j\in F}a_j^2$. Thus, writing
$s=\sum_{j\in F}a_j^2$, we have
$s^2\le\E_\theta\norm{Tv_\theta}^2\le P^2s$. Let $n$ increase.
For the sequence constructed below in $X$, we prove \eqref{profile}
directly with $C_1\norm T$ on the right.

\subsection*{The estimate we shall need}
The signs gave a square root by orthogonality. For the converse we
need $n$ orthogonal tests which are cheap to apply \emph{together}.
They will be the coordinates of a Brownian endpoint.

We use Brownian motion $W$ in $\C^n$ only at dyadic times in $[0,1]$.
Start with $W(1)$ standard complex Gaussian (independent circular
coordinates of variance one) and $W(0)=0$. At each bisection split a
standardised increment $x$ into $(x+y)/\sqrt2,(x-y)/\sqrt2$ with $y$
a fresh independent copy. These are again independent standard Gaussians.
Multiplying by the square root of the new interval length recovers
increments with the right sum. On this product space let $f_t=\E_t f$
denote conditioning on the past through $t$ on \emph{all} grids.
Independence of future increments from the past follows by common
refinement for finite collections, then by a monotone class argument.

A step is an increment $\Delta W_j$ on one grid interval times a
bounded continuous function of the preceding increments on that grid.
Call $f\in L^2$ \emph{holomorphic} if $\E(fu)=0$ for every step $u$.
Write $\HH^2$ for these terminals and $\HH=\HH^2\cap L^\infty$ with
the essential supremum norm. Vector lengths are Euclidean; for
matrices $|\cdot|$ denotes the Hilbert--Schmidt norm.

\begin{proposition}[Simultaneous test]\label{test}
For every linear contraction $S:X\to\HH$ and $p\in A^n$,
\begin{equation}\label{operator}
 \left|\sum_{j=1}^n\E[\ov{W_j(1)}\,S(p_j)]\right|
 \le C_2\sup_{\zeta\in\T}\left(\sum_{j=1}^n|p_j(\zeta)|^2\right)^{1/2}.
\end{equation}
\end{proposition}

For a general $L^\infty$ target, testing scalar combinations gives
$|(S(p_j))_{j\le n}|\le\sup_\T |p|$ a.s. Thus Cauchy--Schwarz gives
$\sqrt n$ in place of $C_2$. Holomorphy removes this entire factor.
The same contraction $S$ must produce all $n$ terminals. In the
notation of Proposition~\ref{forms} this controls the integral norm
of the first-chaos map composed with $S$ on $A$. For comparison,
Bourgain \cite[p.~40]{Bo} considers simultaneous lifting for
Rademacher functions. Here the correlations are with the coordinates
of one Brownian endpoint.
The estimate holds for every contraction $S:A\to\HH$: apply it to
$f\mapsto S(f(r\,\cdot\,))$ on $X$ and let $r\uparrow1$.
The inputs $p_j$ remain in $A$, where radial convergence holds in norm.

We first deduce Theorem~\ref{main}, leaving the proof of the simultaneous
estimate \eqref{operator} to \S\S\ref{sec:kernel}--\ref{sec:cov}.

\subsection*{One sequence, many scales}\label{cutoffs}
We want one sequence $(u_j)$ that can imitate \emph{any} list in
$B_X$. The idea is to write a different list at each scale near $-1$.
Zooming in by a disc automorphism will recover the chosen list.
Let $\phi(z)=(1+z)/(1-z)$ map $\D$ onto the right half-plane.
For integers $r\ge0$ put $b_r=2^{-r^2}$, $s_r=\sqrt{b_rb_{r+1}}$ and
\[
 H_r=\frac{b_r}{b_r+\phi},\qquad h_r=(H_r-H_{r+1})^2,\qquad
 \psi_r=\phi^{-1}\circ(s_r\phi).
\]
These are Liu and Shen's cut-offs \cite[(2)]{LS} with $1-z$ replaced by
$\phi(z)$. Here $h_r\in A$ and $\psi_r$ is a disc automorphism. As there,
$\Re(H_r/H_{r+1})\ge1$, so $|h_r|\le |H_r|^2-|H_{r+1}|^2$.
Thus $\sum|h_r|\le1$ with locally uniform tails, and
$h_r\circ\psi_r\to1$ locally uniformly since $b_{r+1}/s_r=s_r/b_r\to0$.

Choose $(g_{r,j})_{j\ge1}$ by listing each member of a countable dense
subset of $B_X^{\mathbb N}$ infinitely often. The product compact-open
topology is second countable by restriction to concentric compact discs. Put
$u_j=\sum_r h_r\cdot(g_{r,j}\circ\psi_r^{-1})$ and $U_rf=f\circ\psi_r$.
Then $U_ru_j-g_{r,j}\to0$ locally uniformly: the other cut-offs have
total modulus at most $1-|h_r|$ before composition. Thus every unit-ball
list is a simultaneous subsequential limit of $(U_ru_j)_j$. Taking
constant phases that align the $c_j$ gives
$\norm{\sum c_j u_j}=\sum|c_j|$ for finite sums.

We shall use the following consequence twice. Given $x_j\in B_X$,
there is a single contraction $D:X\to X$ with $Du_j=x_j$ for all $j$.
Choose a subsequence recovering the $x_j$ and let $Df$ be the
pointwise limit of $U_rf$ along a free ultrafilter on this subsequence.
Montel's theorem gives $Df\in X$ with $\norm{Df}\le\norm f$.
Using the same ultrafilter for all $f$ gives linearity.

\subsection*{Where finite rank enters}
Fix $T\in\FF(X)$ and a nonempty finite set of indices with $e_j=\norm{Tu_j-u_j}<1$,
relabelled $1,\ldots,n$. Choose $0<\delta<1-\max e_j$.
Write $E=TX$ and let $\mathcal L$ be the span of $f\mapsto f(z)y$,
$z\in\D$, $y\in E$. Some $T'\in\mathcal L$ of norm at most
$(1+\delta)\norm T$ approximates $T$ on the list to within $\delta/2$.
Here is local reflexivity in miniature. By separation it suffices,
for $\ell(L)=\sum_j\lambda_j(Lu_j)$, $\lambda_j\in E^*$, to show
$|\ell(T)|\le(1+\delta)\norm T\norm{\ell|_{\mathcal L}}$.
Choose finitely many $v_i\in B_{E^*}$ norming $E$ within a factor
$1+\delta$. Embed $\mathcal L$ by $L\mapsto(v_iL)_i$ into a finite
$\ell^\infty$-sum of copies of $X^*$. Hahn--Banach gives
$\ell(L)=\sum_i Z_i(v_iL)$ there, with $Z_i\in X^{**}$ and
$\sum_i\norm{Z_i}\le(1+\delta)\norm{\ell|_{\mathcal L}}$.
Put $g_i(z)=Z_i(\mathrm{ev}_z)$; $g_i\in\norm{Z_i}B_X$ since evaluation
is norm-holomorphic by Cauchy's estimates. Testing the generators gives
$\sum_i v_i(y)g_i=\sum_j\lambda_j(y)u_j$. Apply $T$ and take traces on $E$:
$\ell(T)=\sum_i v_i(Tg_i)$, as required.

Here is the point of using evaluations. Although $u_j(s\,\cdot\,)$
need not converge in norm, $T'$ sees only finitely many values.
Thus $p_j(z)=u_j(sz)\in B_A$ satisfy $\norm{T'p_j-u_j}\le e_j+\delta$
for one $s<1$ near one. For $a_j\ge0$ put $q_j=a_jp_j$.
Fix $0<\rho<1$ and write $[v,f]=\int v(\zeta)f(\rho\zeta)\dm$,
$|v|_*=\sup_{f\in B_X}|[v,f]|$. For any $v_j\in L^1(m)$,
\begin{equation}\label{norming}
 \sum_j a_j(1-e_j-\delta)|v_j|_*
 \le (1+\delta)\norm T
  \sup_{\substack{R:X\to X\\\norm R\le1}}
       \left|\sum_j[v_j,R(q_j)]\right|.
\end{equation}
Indeed, choose $x_j\in B_X$ independently with $\Re[v_j,x_j]$
arbitrarily close to $|v_j|_*$. Take the contraction $D$ with $Du_j=x_j$
and put $R=DT'/((1+\delta)\norm T)$. Since
$\norm{DT'p_j-x_j}\le e_j+\delta$, the loss in the unscaled sum
is at most $\sum_j a_j(e_j+\delta)|v_j|_*$. The $p_j$ were fixed
\emph{before} the $v_j$.

\subsection*{Putting a walk on a circle}
We want large individual tests on the left of \eqref{norming} with
small joint action on the right. To this end we dualise Proposition~\ref{test}.
Let $\mathcal J(q)$ be the $L^1(\Omega;X)$ distance of
$\sum_j\ov{W_j(1)}q_j$ from finite sums of terms
\begin{equation}\label{correction}
 b\,u,\qquad b\in X,\quad u\text{ a step}.
\end{equation}
We claim $\mathcal J(q)\le C_2\sup_\D|q|$. If the distance is positive,
Hahn--Banach gives a norm-one functional on $L^1(\Omega;X)$ annihilating
the corrections and attaining the distance on the given sum. For fixed
$b$ its value on $ub$ is $\E[uS(b)]$ by scalar $L^1$ duality. This
defines a linear contraction $S:X\to L^\infty$; annihilation says
exactly that $S(b)\in\HH$. Now apply Proposition~\ref{test}.

Fix a correction $C$. Put its steps on a common grid of $d$ intervals
by summing increments. Replace each $\sqrt d\,\Delta W_j$ by
$M^{-1/2}\sum_{r=1}^M\xi_r$ with fresh independent uniform phases.
Write $N=dM$, $Z_j$ for the endpoint and $C_N$ for the correction.
The central limit theorem gives the required Gaussian limit since
$\Re(\bar t\xi_r)$ has variance $|t|^2/2$. The residual norm is
continuous with at most linear growth in the $dn$ inputs. Their joint
second moment is $dn$, so truncation gives convergence of its mean.

Number the phases from zero by grid interval, coordinate, then position
in the sum. Substitute $\xi_\ell=\zeta^{Q^\ell}$. For fixed $N$, continuous averages
converge to product averages as the integer $Q\to\infty$: check characters.
The last nonzero exponent determines the sign of the substituted
frequency for large $Q$.

Take $v_j=\ov{Z_j}$ after substitution. Each term of $C_N$ is $b$
times a fresh phase times a continuous function of earlier phases.
Approximate these past factors uniformly by trigonometric polynomials,
obtaining a correction $\widetilde C_N$. For large $Q$ each resulting
scalar factor $c(\zeta)$ has strictly positive frequencies, so
$[c,R(b)]=0$. Subtract the correction inside the pairing. Contractivity
at each interior point gives, for every $0<\rho<1$,
\[
 \sup_{\norm R\le1}\left|\sum_j[v_j,R(q_j)]\right|
 \le\int_\T\left\lVert\sum_j v_j q_j-\widetilde C_N\right\rVert_X\dm .
\]
The right side is independent of $\rho$. As $Q\to\infty$ it tends
to the average over independent phases.

For the left side of \eqref{norming} we need a bounded analytic
function correlated with $Z_j$. Give walk $j$ a brake. For $N\ge4$ set
\[
 Y_0=0,\qquad Y_{k+1}=Y_k+N^{-1/2}\xi_{k+1}(1-|Y_k|^2)
\]
using its own phases in order. Then $|Y_k|\le1$ by induction since
$s+(1-s^2)/2\le1$ for $0\le s\le1$. Orthogonality gives
$\E|Y_k|^2\le k/N$ and
\[
 \E[\ov{Z_j}Y_N]=N^{-1}\sum_{k<N}(1-\E|Y_k|^2)\ge(N+1)/(2N).
\]
Each increment is a fresh phase times a polynomial in the past phases
and their conjugates. For large $Q$ the substituted $Y_N$ is analytic
and the circle pairing is exact: every nonconstant character of
$\ov{Z_j}Y_N$ retains nonzero frequency. Hence
$\liminf_{\rho\uparrow1}|v_j|_*\ge1/2$.

In \eqref{norming} let $\rho\uparrow1$, then $Q\to\infty$. Remove
the polynomial approximation, then let $M\to\infty$.
Only now take the infimum over $C$. By Proposition~\ref{test},
\[
 \tfrac12\sum_j a_j(1-e_j-\delta)
 \le (1+\delta)\norm T\mathcal J(q)
 \le C_2(1+\delta)\norm T \left(\sum_j a_j^2\right)^{1/2}.
\]
Let $\delta\downarrow0$, take $a_j=1-e_j$ and exhaust the indices with
$e_j<1$. This gives \eqref{profile} for finite-rank maps with
$C_1=2C_2$, hence the lower price.

\subsection*{From fixed inputs to the whole ball}
For $T\in\FF(X)$ choose any $x_j\in B_X$ and again take a contraction
$D$ with $Du_j=x_j$. For finitely many $t_j\ge0$ choose $M>0$
larger than all of them.
By the triangle inequality,
\[
 (t_j-\norm{Tx_j-t_ju_j})_+
 \le M(1-\norm{M^{-1}TDu_j-u_j})_+ .
\]
Apply \eqref{profile} to $M^{-1}TD$. The $\ell^2$ norm on the left
is at most $C_1\norm T$. For fixed inputs and scales this finite
inequality passes to $\ov{\FF(X)}$ by continuity. Now take independent
suprema and increase the finite set. This proves Theorem~\ref{main}
subject to Proposition~\ref{test}.

The finite inequality also passes to strong limits of nets of
finite-rank operators bounded by $M$, giving $\norm{G(T)}_2\le C_1M$.
Each finite sum uses convergence only at its chosen inputs. Thus for
\emph{every} bounded $T:A\to X$, $x_j\in B_A$ and $t_j\ge0$,
\[
 \left(\sum_j(t_j-\norm{Tx_j-t_ju_j})_+^2\right)^{1/2}\le C_1\norm T .
\]
Indeed, precompose $T$ with the Fej\'er means $X\to A$. These
finite-rank contractions converge in norm on each element of $A$.

\section{A positive kernel and a moving endpoint}\label{sec:kernel}

Why a second moment for a first-order estimate? We shall write the
integrand as $vKu$ with $K\ge0$. Cauchy--Schwarz puts the Brownian
increment on just one side of $K$, at the cost of squaring it.
Freeze the vector on that side at the start of the interval; the
other can move freely. Lemma~\ref{cov} controls the frozen side.
We use it to prove Lemma~\ref{rep}, deduce Proposition~\ref{test} in
\S\ref{sec:operators} and prove Lemma~\ref{cov} in \S\ref{sec:cov}.

Write $f[s]=\int_\T\zeta^s f(\zeta)\dm$ for a circle moment and
$f_t$ for conditioning in Brownian time. Thus $s>0$ reads a
\emph{negative} frequency.

The point of Lemma~\ref{cov} is that one majorant works for all
directions, independently of the Brownian dimension. Lemma~\ref{rep}
then gives an $L^1$ bound independent also of the number of moments.

\subsection*{The calculus we need}
Let $D$ be the closed $L^2$ span of the steps. Then
$L^2=\C\oplus D\oplus\ov D$ orthogonally, so $\HH^2=\C\oplus D$,
with mean-zero part $\HH^2_0=D$.
For orthogonality, products of two or three steps have mean zero:
refine to a common grid and rotate the last increment. For completeness
telescope a character $\prod_r e^{i\langle t_r,x_r\rangle_{\R}}$ of the
standardised increments, replacing means by factors from left to right.
The linear terms with their past multipliers belong to $D+\ov D$.
The centred Taylor errors are orthogonal, of total mean square
$O_n(\sum_r|t_r|^4)$. Splitting each $t_r$ into two copies of $t_r/\sqrt2$
halves this bound without changing the character. The characters are
total by Fourier uniqueness: child differences recover every innovation.

The triple identity puts products of two steps in $D$. Thus if
$f\in\HH$ and $u$ is a step, $fu$ has mean zero and pairs to zero
with every step. By density $\HH\cdot D\subset D$, hence
$\HH\cdot\HH^2\subset\HH^2$. For $f\in\HH^2$ we have $f_t\in\HH^2$ and
$b(f-f_t)\in D$ for every bounded time-$t$ variable $b$. Check this
on a common grid for steps and continuous past cylinders. Approximate
$b$ a.s.\ by uniformly bounded such cylinders, then $f$ in $L^2$.
Thus $\E[b(f-f_t)(g-g_t)]=0$ for $f,g\in\HH^2$, giving the product
rule $\E_t(fg)=f_tg_t$.

Call a bounded $f$ \emph{holomorphic after $a$} if $f-f_a\in D$.
The same argument for future differences gives the product rule from
$a$ on. Multiplication by $g\in\HH$ preserves this property:
$fg-f_ag_a=(f-f_a)g+f_a(g-g_a)$.

Charge a jump $u$ the \emph{toll} $T(u)=|u|^2\min(1,|u|)$.
For $f\in\HH^2$, $\sum_s\E T(\Delta f_s)\to0$ under refinement;
$\Delta$ goes to the next grid point. Use Gaussian third moments for
finite sums of steps, then $L^2$ approximation, orthogonality of the
differences and $T(x+y)\le8(T(x)+|y|^2)$. This also works after $a$.

If $f\in\HH^2$ and $\Re f\le B$ then $\Re f_s\le B$. Telescope $e^{f_s}$ to second
order. Both nonconstant terms have conditional mean zero since
$\E_s(\Delta f_s)^2=0$. Taylor's formula for small jumps and the
triangle inequality otherwise bound the error by $4e^B T(\Delta f_s)$.
Starting at $t$ gives $\E_t e^f=e^{f_t}$. Differentiate the mean
identity for $f+rg$ at real $r=0$ to get $\E[e^f g]=e^{\E f}\E g$
for $g\in\HH^2$ of bounded real part (dominate by a multiple of $|g|$).
Such $g$ are dense: a real $L^2$ variable $v$ is the real part of
$\E v+2P_Dv$, with $P_D$ orthogonal projection. Truncate $v$ first;
imaginary constants are free. Hence $e^f\in\HH$.

\begin{lemma}[Positive second moment]\label{cov}
Fix a dyadic cell $I=[a,b]$ of length $h$ and let $\beta=(W(b)-W(a))/\sqrt h$.
Let $M$ be a nonnegative random trigonometric polynomial of bounded
degree with bounded coefficients, $M[0]$ measurable at $a$, and
$M[s]$ holomorphic after $a$ for $s\ge1$. If $\norm{\E M}_2^2\le128$
and $B=\E M[0]$, there is an integrable $b_I\ge0$ such that
\begin{equation}\label{positive}
 \E[M(\zeta)|v^*\beta|^2]\le b_I(\zeta)\quad(|v|\le1),\qquad
 \int_\T b_I\dm\lesssim\sqrt B .
\end{equation}
\end{lemma}

\begin{lemma}[A representative before projection]\label{rep}
Let $N$ be jointly measurable and bounded on $\Omega\times\T$, continuous
in the circle variable, with $\E|N|\le1$ pointwise and $N[s]\in\HH$
for $s\ge1$. For each integer $d\ge1$ there is a vector
trigonometric polynomial $U$ of degree $<d$ (frequencies $|s|<d$) with
\begin{equation}\label{mom}
 \int |U|\dm\lesssim1,\qquad
 U[s]=(1-s/d)\E[\ov{W(1)}N[s+1]]\quad(0\le s<d).
\end{equation}
\end{lemma}

\begin{proof}[Proof of Lemma~\ref{rep} assuming Lemma~\ref{cov}]
The positive frequencies of $U$ are ours to choose. We use this freedom
to sum in $L^1$ before applying any Fourier projection.

\smallskip
\noindent\textit{A matrix factorisation.}
Every bounded measurable Hermitian matrix $D\ge I$ of finite size is $A^*A$ with
$A,A^{-1}$ entrywise in $\HH$. Let $P$ project in $L^2$ onto
$\HH^2_0$, entrywise. For $0<\delta\le1/\norm D_\infty$ the map
$X\mapsto P(X-\delta D(I+X))$ has Lipschitz constant at most
$1-\delta$ in Hilbert--Schmidt $L^2$ since
$0\le I-\delta D\le(1-\delta)I$. At its fixed point put
$L=I+X$. Then $\E L=I$ and $P(DL)=0$, so $L,(DL)^*$ have entries in $\HH^2$.

We need $L^*DL$ to be constant. For fixed $v$, $Z=v^*(DL)^*Lv\ge0$
is a sum of products of two $\HH^2$ variables. Thus
$\E(gZ)=\E g\,\E Z$ for $g\in\HH$.
We only know $Z\in L^1$, so test with a bounded exponential.
Given an event $S$, take $f\in\HH^2$ with $\Re f=\ind_S$.
For $g=e^{tf}$, $t$ real, taking moduli gives
\[
 e^{t\Prob(S)}\E Z\le\E[e^{t\ind_S}Z].
\]
Equality at zero forces equal derivatives there:
$\E[\ind_S Z]=\Prob(S)\E Z$. Thus $Z$ is constant. By polarisation
$L^*DL=C^*C$ is deterministic. If $Cv=0$ then $Lv=0$ a.s., so $v=0$.
Set $A=(C^{-1})^*(DL)^*$. Then $A^{-1}=LC^{-1}$ and $A^*A=D$,
which bounds both factors.

\smallskip
\noindent\textit{One shift for all the moments.}
Where will the factor $1-s/d$ in \eqref{mom} come from? Shift $d$
blocks $s$ places and count the survivors.
On $\bigoplus_{r=1}^d\C^r$ read block $r$ of $v$ as a polynomial
$v_r$ of degree $<r$. Use this factorisation for the Gram matrix of
\[
 |Av|^2=\sum_{r=1}^d\int |v_r(\zeta)|^2 w\dm,
  \qquad w=1+|N|.
\]
Indeed this form dominates $|v|^2$ by Parseval. Let $J$ move block
$r$ to $r+1$ by multiplication by $\zeta$, dropping the last block.
Then $Q=AJA^{-1}$ is a contraction and $Q^d=0$. Define
\[
 x=d^{-1/2}A(1,\ldots,1),\qquad
 yAv=d^{-1/2}\int\zeta N\sum_r v_r\dm ,
\]
where each $1$ is a constant polynomial. All entries of $x,y,Q$ are
in $\HH$: the row before changing basis uses only $N[1],\ldots,N[d]$.
Now $yQ^s x=(1-s/d)N[s+1]$ for $0\le s<d$, since each of the $d-s$
surviving blocks contributes $N[s+1]/d$.

For every analytic polynomial $p$,
\begin{equation}\label{square}
 \E|p(Q)x|^2,\quad \E|y p(Q)|^2\le2\norm p_2^2 .
\end{equation}
Write $p_{<r}$ for the truncation to degrees below $r$. Then
$|p(Q)x|^2=d^{-1}\sum_r\int|p_{<r}|^2w\dm$. The row acts on $Av$ by
$d^{-1/2}\int\zeta N\sum_r v_r p_{<d-r+1}\dm$. By Cauchy--Schwarz
and $|N|\le w$, its squared norm has the same upper bound, with the
truncations in reverse order. Take expectations using $\E w\le2$.
Only \emph{unweighted} partial sums have been estimated in $L^2$.

Use one positive kernel at every time. Put
$G=(I-\bar\zeta Q)^{-1}=\sum_{s<d}\bar\zeta^sQ^s$. Then
\[
 K=G+G^*-I=G^*(I-Q^*Q)G\ge0
 \qquad(\bar\zeta QG=G-I).
\]
Thus $K[s]=Q^s$ for $s\ge0$, in particular $\int K\dm=I$.
For $x_t=\E_t x$, $y_t=\E_t y$,
\begin{equation}\label{density}
 \norm{\E[x_t^*K x_t]}_2,\quad
 \norm{\E[y_t K y_t^*]}_2\le2\sqrt2 .
\end{equation}
Indeed $\E[x_t^*Q^s x_t]$ and $\E[x_t^*Q^s x]$ both equal
$\E[x_t^*(Q^s)_t x_t]$ by conditional multiplicativity.
Pair with the coefficients of $p$: Cauchy--Schwarz, Jensen and
\eqref{square} give $|\E[x_t^*p(Q)x]|\le2\norm p_2$. Thus the moments
for $s\ge0$ have $\ell^2$ norm at most two. The density is real, so
Parseval counts each at most twice. For the row use
$\E[y_t Q^s y_t^*]=\E[y Q^s y_t^*]$.

\smallskip
\noindent\textit{Freeze just one vector.}
For a dyadic cell $I=[a,b]$ of length $h$ put $\Delta_I f=f_b-f_a$ and
\[
 \B_I(v,u)=\E[\ov{\Delta_I W}\,v Ku].
\]
For a bounded time-$a$ column $u$ with $\norm{\E[u^*Ku]}_2^2\le128$
and any bounded row $v$, if $\E|u|^2,\E|v|^2\le e$ then
\begin{equation}\label{freeze}
 \norm{\B_I(v,u)}_1\lesssim\sqrt h\,e^{3/4}.
\end{equation}
Apply Lemma~\ref{cov} to $M=u^*Ku$. Its mass is $|u|^2$ and
$u^*Q^s u$ is holomorphic after $a$ since the multipliers $\bar u_i u_j$
are known at $a$. At each $\zeta$, test in a unit direction. Cauchy--Schwarz for $K$
and then in probability gives
\[
  |\B_I(v,u)|^2\le h\,\E[vKv^*]\,b_I .
\]
Integrate the square root using Cauchy--Schwarz, $\int K\dm=I$
and \eqref{positive}. This proves \eqref{freeze}. For a frozen row
with the analogous density bound and any bounded column use $M=vKv^*$.

\smallskip
\noindent\textit{Subdivide only what is left.}
Freezing a whole vector afresh on each interval of length $h$ would
cost $O(\sqrt h)$ per interval. This adds up rather badly. Instead
we freeze each increment on its right neighbour, an interval just
as long as the one that produced it.

The desired moments are those of $\B_{[0,1]}(y_1,x_1)$. Expand this as
\[
 \B_{[0,1]}(y_0,x_1)+\B_{[0,1]}(y_1-y_0,x_0)+E_{[0,1]},
 \qquad E_I=\B_I(\Delta_I y,\Delta_I x).
\]
The first two terms cost $O(1)$ in $L^1$ by
\eqref{square}--\eqref{freeze}. Write $\equiv$ for equality of the
moments of orders $s\ge0$. For the left and right halves $I_-,I_+$,
\begin{equation}\label{split}
 \begin{split}
 E_I&\equiv E_{I_-}+E_{I_+}+L_I,\\
 L_I&=\B_{I_+}(\Delta_{I_-}y,\Delta_I x)
        +\B_{I_+}(\Delta_{I_+}y,\Delta_{I_-}x).
 \end{split}
\end{equation}
For the left Brownian increment, condition at the midpoint $c$:
$\E_c[(y_b-y_a)Q^s(x_b-x_a)]=\E_c[(y_c-y_a)Q^s(x_c-x_a)]$
by multiplicativity.
For the right increment simply expand. The symbol $\equiv$ matters:
we have no such product rule for the adjoint powers.

Put $e_I=\E(|\Delta_I x|^2+|\Delta_I y|^2)$. In each term of $L_I$ the
frozen increment has second moment at most $e_I$, as does the moving
one, by orthogonality. The frozen density has bounded $L^2$ norm by
\eqref{density}: for instance
\[
 \E[(x_c-x_a)^*K(x_c-x_a)]
 \le2\E[x_c^*Kx_c]+2\E[x_a^*Kx_a].
\]
The squared norm is at most $(4\cdot2\sqrt2)^2=128$. Thus
$\norm{L_I}_1\lesssim |I|^{1/2}e_I^{3/4}$. At dyadic level $\ell$,
$\sum_I e_I\le4$ by orthogonality and \eqref{square}. Hence
\[
 \sum_{|I|=2^{-\ell}}\norm{L_I}_1
 \lesssim 2^{-\ell/2}(2^\ell)^{1/4}\Big(\sum_I e_I\Big)^{3/4}
 \lesssim 2^{-\ell/4}.
\]
The exponent $3/4$ is decisive: $1/2$ would give a constant per level.

The leaves need only disappear one coefficient at a time. Fix $N,n,d$.
Splitting at $|\Delta_I W_i|=r>0$ gives, for $0\le s<d$,
\[
 |E_I[s]_i|\le\tfrac r2 e_I+C_{N,d}r^{-2}\E|\Delta_I W_i|^3 .
\]
Use $\norm{Q^s}_{\op}\le1$ and, on large jumps, boundedness of $x_t,y_t$.
The cubic moments sum to $2^{-\ell/2}\E|W_i(1)|^3$. Let $\ell\to\infty$,
then $r\downarrow0$. Thus the sum of the leaf moments tends to zero.
Take $U$ to be the two root terms plus the $L^1$-convergent sum of
all $L_I$. Each term has degree $<d$ because $K$ does. Such polynomials
form a closed subspace of $L^1$ by finite dimensionality.
Each moment is continuous on $L^1$, so summing \eqref{split}
gives \eqref{mom}.
\end{proof}

\section{From moments back to operators}\label{sec:operators}

\begin{proof}[Proof of Proposition~\ref{test} assuming Lemma~\ref{cov}]
We need to undo two operations: smoothing the input and dividing the
kernel by a weight. We remove the smoothing by a limit. To undo the
division we split the weight into two analytic factors and estimate
their product by Green's formula.

Fix $S$. We first represent its action on the Fej\'er means
$\sigma_{k-1}f=\sum_{0\le j<k}(1-j/k)\hat f(j)z^j$, $k\ge1$.
On $1,z,\ldots,z^{k-1}$ the values of $S$ define a functional of norm
at most one on their span a.s.\ (use a countable dense set of coefficients).
To extend measurably, take a countable list in $B_{C(\T)^*}$ dense on
these monomials. By Hahn--Banach some member matches all $k$ values
within $1/(k+1)$. Take the first and repair each discrepancy with the
corresponding Fourier coefficient functional. The resulting $L$ is
scalarly measurable and $\norm L\le2$. Put
\[
 g(\zeta)=k^{-1}\sum_{u,v<k}\zeta^{v-u}L(z^{u-v}).
\]
The sum starts at zero. Positivity and mass one of the Fej\'er kernel
give $\int|g|\dm\le2$ (pair with a phase and move $L$ outside). Also
$g[j]=(1-j/k)S(z^j)$ for $0\le j<k$.

Choose a polynomial $p_0$ with real part majorising
$\frac12\log(1+\E|g|)$ on $\T$ within one, by trigonometric
approximation. Put $H=e^{p_0}$, $D=e^{-2p_0}$, $N=\bar\zeta gD$.
Then $\norm H_2^2\le3e^2$ and $\E|N|\le1$. Why shift by $\bar\zeta$?
The exponent $v-u-1$ is negative precisely for $u\ge v$, where
$L(z^{u-v})=S(z^{u-v})\in\HH$. This includes the diagonal.
Expanding $D$ up to the pole leaves finitely many negative powers
with coefficients in $\HH$ and a regular part in $A$. Under any disc
automorphism $\varphi$ the regular part stays in $A$ and $\bar\zeta^j$
becomes $\ov\varphi^j$. Thus Lemma~\ref{rep} applies to $N\circ\varphi$.

Let $\ov F$ be the strictly negative part of $\E[\ov{W(1)}N]$,
so $F$ is an analytic polynomial vector. With $F_v=F\circ\varphi-F(v)$,
$v=\varphi(0)$, we have
\[
 \left|\int \ov{F_v}\cdot G\dm\right|\le C\norm G_\infty
 \qquad(G\in A^n,\ G(0)=0),
\]
where $C$ is the constant in \eqref{mom}. Indeed $\ov{F_v}$ is the
strictly negative part after composition. For $G=\zeta^j e_i$, $j\ge1$,
\eqref{mom} gives the pairing as the limit of
$\int\bar\zeta U\cdot G\dm$ as $d\to\infty$. Now use linearity and density.

\smallskip
\noindent\textit{An analytic test of its own size.}
We would like to test against $F_v$ itself. Its supremum norm may be
too large. To estimate the loss from damping it we use Green's formula
at zero. With $\Delta_0=\partial\bp=\tfrac14\Delta$ and normalised
area $dA$, put $d\mu(z)=2\log(1/|z|)\,dA(z)$. Thus
\[
 \int_\D\Delta_0 u\,d\mu=\int_\T u\dm-u(0)
 \qquad(u\in C^2(\ov\D)).
\]
Taking $u=|z|^2$ shows that $\mu$ is a probability.

Choose a polynomial $B$ with $\Re B=|F|^2$ on $\T$. We claim
\begin{equation}\label{osc}
 A_0:=\max_{\ov\D}(\Re B-|F|^2)\le96eC^2+1 .
\end{equation}
The gap is nonnegative by the maximum principle. For any positive
upper bound $A_1$ on it put $q=(|F|^2-\Re B)/A_1$. Since $-1\le q\le0$,
for any scalar or vector $f$ analytic on a neighbourhood of $\ov\D$,
\[
 \Delta_0(e^q|f|^2)=e^q\big(|f'+f\partial q|^2+|f|^2|F'|^2/A_1\big).
\]
Green's formula therefore gives
$\int_\D |f|^2|F'|^2\,d\mu\le eA_1\norm f_2^2$.
If $A_0>0$, move an interior maximiser $v$ to the centre by taking
$\varphi(z)=(v-z)/(1-\bar v z)$. Use $F_v$ and
$B_v=B\circ\varphi-2\ov{F(v)}\cdot F_v-|F(v)|^2$ up to an imaginary
constant making $B_v(0)$ real. The gap simply composes with $\varphi$,
so the same estimate holds for $F_v$ with $q\circ\varphi$ in place of $q$.
Hence $\int|F_v|^2\dm=A_0$ and, since
$\Delta_0|F_v|^4\le4|F_v|^2|F_v'|^2$, the preceding bound with
$A_1=A_0$ gives $\int|F_v|^4\dm\le4e A_0^2$.

Take $r=24eA_0$, $D_v=(1+B_v/r)^{-1}$ and test against $G=D_vF_v$.
Since $\Re B_v\ge |F_v|^2$, we have $\norm G_\infty\le\sqrt r$ and
$|1-D_v|^2\le1-\Re D_v$. The mean of the latter is
$1-D_v(0)=A_0/(r+A_0)\le1/(24e)$. Thus by Cauchy--Schwarz
\[
 A_0\le C\sqrt r+\norm{F_v}_4^2\norm{1-D_v}_2
 \le C\sqrt r+A_0/\sqrt6\le C\sqrt r+A_0/2 ,
\]
which proves \eqref{osc}.

\smallskip
\noindent\textit{Testing the operator.}
For a polynomial vector $p$ of degree below $k$ and supremum norm
at most one put $J=zHp$. Since $H^2D=1$,
\[
 \sum_j\E[\ov{W_j(1)}S(\sigma_{k-1}p_j)]
 =\int \ov F\cdot HJ\dm .
\]
Rotate the integrand and take its real part. Its value at zero is
zero and its $\Delta_0$ is bounded above by
$|F'|^2(|J|^2+|H|^2)+|H'|^2+|J'|^2$ by Young's inequality.
Integrating against $\mu$ gives at most $(eA_1+1)(\norm H_2^2+\norm J_2^2)$, with
$A_1=96eC^2+1$. The bound is uniform in $k$ since
$\norm J_2\le\norm H_2\le\sqrt3 e$. Let $k\to\infty$, rescale and
use polynomial density in $A$.
\end{proof}

\section{The positive second moment}\label{sec:cov}

\begin{proof}[Proof of Lemma~\ref{cov}]
Extend $M$ harmonically and add a constant $0<m_0\le1$, using $M,B$
for the shifted data. The coefficient bounds give one $K$ with
$m_0\le M\le K$ and $|F|\le K$ throughout the closed disc, where
$F=\bp M$ is holomorphic after $a$ since only negative modes contribute.
Put
\[
 p=\E M,\qquad Z=\E[M(\beta\beta^*-I_n)],\qquad
 \mathcal D=\frac{|\bp Z|^2}{2p+|Z|}.
\]
Then $p(0)=B$ and $Z(0)=0$: the mass is known at $a$. Our majorant
will be $p+|Z|$. Differentiating a smoothed norm of $(p,Z)$ brings
in $\mathcal D$. The task is to show $\int_\D\mathcal D\,d\mu\lesssim B$,
with $\mu$ as in \S\ref{sec:operators}. At each point a martingale
estimate bounds $\mathcal D$ by a scalar average. Green's formula
will then integrate that average over the disc.

\subsection*{One direction at one point}
Fix $z$. On a dyadic refinement write $\Delta$ for one step,
$s'$ for the successor of $s$, and $v_s(U)=\E_s|\Delta U|^2$.
On the cell $I$ put $q=(s'-s)/h$; thus $\sum_{s\in I}q=1$,
where sums include precisely the steps with both ends in $I$.
Write $\beta_s=\E_s\beta$ and $V_s=L\beta_s$ for a fixed matrix
$|L|\le1$. In particular $\E_s[\Delta\beta\,\Delta\beta^*]=qI_n$.
Set
\[
 Y=\Re\sum_{ij}L_{ji}(\bp Z)_{ij},\qquad
 B_V=\E[M(1+|V_1|^2)]\le 2p+|Z|.
\]
The bound follows by testing the centred matrix row by row.
As $q\to0$,
\begin{equation}\label{pairing}
 Y=\sum_{s\in I}\E y_s+o(1),\qquad
 y_s=\Re\,\E_s[\Delta F\,V_s\cdot\ov{\Delta\beta}],
 \qquad y_s^2\le q|V_s|^2v_s(F).
\end{equation}
Telescope $F_s V_s\cdot\ov{\beta_s}$. The term with $F_s$ and two
increments sums to $\operatorname{tr}(L)\E F$, cancelling the mean.
The product rule gives $\E_s[\Delta F\,\Delta V]=0$. The triple terms cost
$(\sum\E v_s(F))^{1/2}(\sum\E|\Delta\beta|^4)^{1/2}=O_n(\sqrt q)$
for fixed data. Conditional Cauchy--Schwarz gives the last bound
in \eqref{pairing}.

At time $s\ge a$ abbreviate
$P=\E_s M$, $R=\exp(\E_s\log M)$, $b=F/M$, $c=F_s/P$.
Fix $0<\eta\le1$, $\tau>0$. Define
\begin{equation}\label{cost}
 \begin{split}
 u&=(M-P)/(M+P),\qquad
 w=\sqrt{PR}+\frac{(MP)^2}{(M+P)^3(u^2+\eta^2)^{1/4}},\\
 A_s&=\E_s[w|b-c|^2],\qquad A_* = A_s+\eta^2 K^2/m_0+\tau^2 .
 \end{split}
\end{equation}
The first term of $w$ suffices for the forward clock below. The second
gives extra weight where $M$ is close to $P$; this is what makes the
backward clock work. Both come from differentiation on the disc.
We claim, with an absolute constant $C_*$,
\begin{equation}\label{weighted}
 2rY-r^2 C_* B_V\le\liminf_{q\to0} q\sum_{s\in I}\E A_*
 \qquad(r\ge0).
\end{equation}
The right side is independent of $L$. Choose $L$ to give
$Y=|\bp Z|$ and optimise in $r$ with $B_V$ replaced by $2p+|Z|$:
the right side dominates $\mathcal D/C_*$.

\subsection*{Running a clock forwards and backwards}
Complete $\frac12\log M$ to a holomorphic terminal and exponentiate
to get $H,1/H\in\HH$ with $|H_s|^2=R$. Write $G=F/H$, $\Xi=F/H^2$;
both are holomorphic after $a$. Below write $x_s=\E_s\Xi$, $d=|G_s|$ and
$Q=\E_s|\Xi|^2+\tau^2/K$. By the product rule $G_s=x_sH_s$ and
$F_s=G_sH_s$. Since $|\Xi|=|b|$, $w\ge R$ and
$\sqrt R\,|c|=(R/P)d$, conditional triangle inequalities give
\begin{equation}\label{easy}
 d\le\sqrt{R\,\E_s|\Xi|^2}\le\sqrt{A_s}+(R/P)d,\qquad
 RQ\le3A_*+2d^2,\qquad A_*\ge\eta^2d^2+\tau^2 .
\end{equation}

We need to control the variance of $F$ in units of $A_*$. When $A_*$
is comparable to $d^2$ or larger, we can measure fluctuations directly.
When $A_*$ is tiny, $G$ is close to $c\ov H$. How much can a holomorphic
martingale move while staying close to an antiholomorphic one?

Call a $[0,1]$-valued submartingale $U$ on the grid in $[a,1]$ a clock, with
drift $\dot U_s=\E_s U_{s'}-U_s$. For any square-integrable martingale $J$,
\begin{equation}\label{clock}
 \sum_s\E[|J_s|^2\dot U_s]\le4\E|J_1|^2 .
\end{equation}
Indeed Jensen's inequality for the convex function $|x|^2/(2-u)$ gives
$\E_s[|J_{s'}|^2/(2-U_{s'})]\ge |J_s|^2/(2-U_s-\dot U_s)$.
This exceeds $|J_s|^2/(2-U_s)$ by at least $|J_s|^2\dot U_s/4$.
Telescope; the terminal value is at most $|J_1|^2$.

For the forward clock $U_s=|x_s|^2/Q$, completing the square gives
\[
 \dot U_s=\E_s\frac{|\Delta x-x_s\Delta Q/Q|^2}{Q_{s'}}
 \ge \frac{v_s(\Xi)}{2Q}-e_s .
\]
Indeed the real jump $\Delta Q$ cannot cancel the component of
$\Delta x$ perpendicular to $x_s$ (use any axis at zero). This component
has conditional mean square $v_s(\Xi)/2$ since $\E_s(\Delta x)^2=0$.
Replacing $Q_{s'}$ by $Q\ge\tau^2/K$ after projection costs at most a
fixed multiple of $\E_s[|\Delta x|^2|\Delta Q|]$.
For bounded jumps Young's inequality bounds the product by
$\sigma|\Delta Q|^2+C_\sigma T(\Delta x)$. By square summability
and the vanishing toll, $\sum_{s\in I}\E e_s\to0$: first refine,
then send $\sigma\downarrow0$. Below $e_s$ may denote any such
nonnegative error.

Expansion of $F=GH$, $G=\Xi H$ gives
\[
 v_s(F)\le3(Rv_s(G)+d^2v_s(H))+e_s,\qquad
 v_s(G)\le3(Rv_s(\Xi)+|x_s|^2v_s(H))+e_s .
\]
Indeed the squared product of two bounded jumps is controlled by
their tolls. For $A_*\ge4^{-16}d^2$, \eqref{easy} therefore gives
$v_s(F)\lesssim A_*(R\dot U_s+v_s(H))+e_s$.

\smallskip
\noindent\textit{At low cost run the clock backwards.}
Use $t=t_k=2^{-k}/4$, $0\le k<N$, stopping with $t_N^8\le\eta$.
The remaining steps fall in shells
\[
 (t/2)^{16}d^2\le A_*\le t^{16}d^2,\qquad d\ge\tau,\quad\eta\le t^8 .
\]
For each shell set $\rho=1024t^9$ and run a single recursion
all the way back from time one:
\[
 U^t_1=1,\quad U^t_s=(\E_s U^t_{s'}-f_s)_+,\qquad
 f_s=\frac1{32\rho^2}\left(\frac{v_s(G)}{|G_s|^2}
                        +\frac{v_s(H)}{|H_s|^2}\right)
\]
with zero quotient at zero. This clock has drift $f_s$ wherever
$U^t_s>0$. On that part of the shell
$v_s(F)\le96\rho^2 d^2 R\dot U^t_s+e_s
\lesssim A_*R t^2\dot U^t_s+e_s$.

One may quit for nothing or pay $f_s$ to continue, collecting one at
time one. Why continue? We show that the probability of being on the
shell with $U^t_s=0$ tends to zero uniformly in $s$.
On the shell $d>0$ and $\sqrt{A_s}\le t^8d$, so
\eqref{easy} gives $R/P\ge1-t^8$ and $w\ge\sqrt{PR}\ge P/2$.
Write $x=M/P$, $v=(u^2+\eta^2)^{1/4}$. Since $\E_s\sqrt M\ge\sqrt R$,
$\E_s(\sqrt x-1)^2=2-2\E_s\sqrt x\le2t^8$.
For $1/2\le x\le2$ the second term of $w$ gives
$M/w\le(1+x)^3v/x\le54v$; elsewhere $M/w\le2x\le24(\sqrt x-1)^2$.
Since $v^4\le4(\sqrt x-1)^2+t^{16}$, we have
$\E_s v\le(9t^8)^{1/4}\le2t^2$. Thus $\E_s(M/w)\le210t^2$.
Cauchy--Schwarz against $A_s$ gives
\begin{equation}\label{close}
 \E_s|G-c\ov H|=\E_s[\sqrt M|b-c|]\le128t^9 d,\qquad
 d/2\le|cH_s|\le d .
\end{equation}

The gain from $t^8d$ to $t^9d$ gives the summable factor $t^2$ in
the drift estimate above. Freeze $c,d$ at time $s$ on the shell and put
$X'_j=\E_jG/(\rho d)$, $Y'_j=\bar c\,\E_jH/(\rho d)$ and
$Z'_j=X'_j-\ov{Y'_j}$ for $j\ge s$. Set the multipliers to zero
off this time-$s$ event. On it, by \eqref{close},
$|X'_s|=1/\rho$, $|Y'_s|\ge1/(2\rho)$ and $\E_s|Z'_1|\le1/8$.
Stop at time one or at the first $j\ge s$ with
\[
 |Z'_j|\ge1/2\quad\text{or}\quad
 \max(|X'_j-X'_s|,|Y'_j-Y'_s|)\ge1/(4\rho),
\]
whichever comes first. Call this time $\sigma$, with $\sigma=s$ off
the shell. The difference detects \emph{both} motions:
$\E_j[\Delta G\,\Delta H]=0$, so telescoping gives
\[
 \begin{split}
 D&:=\E_s\sum_{s\le j<\sigma}(v_j(X')+v_j(Y'))
    =\E_s\big[|X'_\sigma-X'_s|^2+|Y'_\sigma-Y'_s|^2\big]\\
  &=\E_s|Z'_\sigma|^2-|Z'_s|^2\le\tfrac14+2\E_s\sum_{j\ge s}T(\Delta Z').
 \end{split}
\]
Indeed $\E_s|Z'_\sigma|\le\E_s|Z'_1|\le1/8$. Up to modulus two, the
square is at most twice the modulus. Beyond two, the last jump from
the disc of radius $1/2$ exceeds $3|Z'_\sigma|/4$, so twice its toll
covers the square.

On the shell the conditional probability of stopping early is at most
$1/4+16\rho^2D$ by Markov's inequality. Before stopping, both moduli
$|X'_j|,|Y'_j|$ are at least $1/(4\rho)$, so
$f_j\le(v_j(X')+v_j(Y'))/2$. Iterate $U^t_j\ge\E_j U^t_{j'}-f_j$
up to $\sigma$. We collect one if $\sigma=1$ and at least zero otherwise.
Since $16\rho^2\le1/2$,
\[
 U^t_s\ge1-(1/4+16\rho^2D)-D/2
 \ge1/2-2\E_s\sum_{j\ge s}T(\Delta Z').
\]
Both multipliers are bounded by $1/(\rho\min(\tau,\sqrt{m_0}))$.
Thus the probability of zero value on the shell is at most
$C(t,\tau,m_0)$ times the total expected toll of $G,H$ from $a$
to one. This tends to zero uniformly in $s$.

\subsection*{Pay before squaring}
Set $g_s=\dot U_s+\sum_t t^2\dot U_s^t$. Let $E_s$ be the union over
the finitely many shells of the events that the step lies on the shell
and $U^t_s=0$. It is known at time $s$ and $\sup_{s\in I}\Prob(E_s)=o(1)$.
Outside $E_s$ we have
\[
 v_s(F)\le C_0 A_* (R g_s+v_s(H))+e_s
\]
for an absolute $C_0$ (one may take $10^{14}$).
By \eqref{clock} applied to $HV$ and $\sum t^2\le1/12$,
$\sum_{s\in I}\E[|V_s|^2R g_s]\le8\E[M|V_1|^2]$.
Here $H_s V_s=\E_s(HV_1)$ although $V_1$ is unbounded.
Also
\[
 \sum_{s\in I}\E[|V_s|^2v_s(H)]
 \le 3\E[M|V_1|^2]+4\E M+o(1).
\]
Indeed write $V_s\Delta H=\Delta(HV)-H_s\Delta V-\Delta H\Delta V$.
Use orthogonality for the first term, $\E_s|\Delta V|^2\le q$
for the second. For the third, $3|\Delta H\Delta V|^2\le
|\Delta H|^2+C|\Delta V|^4$ since $\Delta H$ is bounded;
the fourth moments sum to $O(q)$.

Apply Young's inequality to \eqref{pairing}. On good steps,
$2r y_s$ is at most
\[
 qA_*+r^2 C_0|V_s|^2(R g_s+v_s(H))
       +r^2 e_s/\epsilon+q\epsilon |V_s|^2 .
\]
On bad steps use $\epsilon v_s(F)+r^2q|V_s|^2/\epsilon$ instead.
This is why we kept the pairing linear: $q\sum\E[|V_s|^2\ind_{E_s}]=o(1)$
by the uniform fourth moment, with no assertion about the jump energy
on $E_s$. Sum and refine, make the total error arbitrarily small,
then send $\epsilon\downarrow0$. This proves \eqref{weighted} with
$C_*=11 C_0$.

\subsection*{The disc pays the bill}
Now let $z$ vary. Take a regular conditional law of the finite
coefficient vector of $M$ given the past at $s$, and use this one
law throughout the disc in \eqref{cost}. It is supported a.s.\ on
the compact set of admissible coefficients. For fixed $m_0,\eta>0$
all derivatives below are uniformly bounded there, so we may
differentiate under the conditional integral. This also gives versions
of the costs jointly measurable in the past and $z$.

Thus $b=\bp\log M$, $c=\bp\log P$. Write $b_0=\E_s b$.
Since $\bp\log R=b_0$ and $\Delta_0\log R=-\E_s|b|^2$,
\[
 \Delta_0(-\sqrt{PR})=\sqrt{PR}
 \left(\tfrac12\E_s|b-b_0|^2+\tfrac14|b_0-c|^2\right)
 \ge\tfrac14\sqrt{PR}\,\E_s|b-c|^2 .
\]
For $f(u)=(u^2+\eta^2)^{3/4}$ we have
$f''(u)\ge\tfrac34(u^2+\eta^2)^{-1/4}$. Both $M+P$ and
$(M+P)u$ are harmonic, so the $f'$ terms cancel:
\[
 \Delta_0((M+P)f(u))=(M+P)f''(u)|\bp u|^2,\qquad
 \bp u=\frac{2MP}{(M+P)^2}(b-c).
\]
Thus $\Phi=-\sqrt{PR}+\E_s[(M+P)f(u)]$ satisfies
$|\Phi|\le5P$ and $\Delta_0(4\Phi)\ge A_s$. By Green's formula and
harmonicity of $P$, $\int_\D A_s\,d\mu\le40P(0)$.
Take expectations and average over the grid. Tonelli gives
$\int_\D q\sum_{s\in I}\E A_s\,d\mu\le40B$. Along the dyadic refinements
the pointwise lower limit in \eqref{weighted} is just what Fatou's lemma needs:
\[
 \frac1{C_*}\int_\D\mathcal D\,d\mu
 \le\liminf_{q\to0}\int_\D q\sum_{s\in I}\E A_*\,d\mu
 \le40B+\eta^2K^2/m_0+\tau^2 .
\]
Let $\tau,\eta\downarrow0$ with the floor still fixed.

Finally put $\lambda=(p^2+|Z|^2)^{1/2}$. The real and imaginary parts
of $Z$ are harmonic; their squared $\bp$ derivatives sum to
$|\bp Z|^2$ by pairing entries $ij,ji$ and using $Z=Z^*$.
Differentiating the norm and using $2p+|Z|\le3\lambda$ gives
\[
 \Delta_0\lambda\le (|\bp p|^2+|\bp Z|^2)/\lambda
 \le\Delta_0(p\log p)+3\mathcal D .
\]
After the shift, $\int p^2\dm\le2\cdot128+2m_0^2\le258$. Thus
$B\le\sqrt{258}$, so $B\lesssim\sqrt B$ and
\[
 \int p\log p\dm-B\log B\le 2\int p\sqrt p\dm+2\sqrt B
 \le35\sqrt B .
\]
As $\lambda(0)=B$, Green's formula gives $\int\lambda\dm\lesssim\sqrt B$.
Take $b_I$ to be the original $p+|Z|$. It bounds all the required
quadratic forms and is at most $2\lambda$ for every floor since $Z$
is unchanged. Let $m_0\downarrow0$ on the right. This proves
Lemma~\ref{cov}, hence Lemma~\ref{rep}, Proposition~\ref{test} and
Theorem~\ref{main}.
\end{proof}

\section{One compact set for every weakly compact operator}\label{sec:compact}

For each integer $J\ge4$ we construct a norm-compact $K=K_J\subset B_X$ with
\begin{equation}\label{witness}
 \sup_{f\in K}\norm{Tf-f}_\infty\ge\frac{J-2}{J+2}
 \qquad(T\text{ weakly compact}).
\end{equation}
At $J=64$ we get $62/66$ here and $63/66$ by permutations, possibly
on different sets. Counting tied ticks in \hyperref[rowclocks]{``Two clocks''}
is what gives the denominator $J+2$.

\subsection*{Why not just shrink the list?}
For $w_j>0$ tending to zero, put $K_w=\{0\}\cup\{w_j u_j:j\ge1\}$.
For every $\eps>0$ we have
\[
 \inf_{\substack{T\in\FF(X)\\ \sup_{x\in K_w}\norm{Tx-x}\le\eps}}\norm T
 \asymp \left(\sum_j(1-\eps/w_j)_+^2\right)^{1/2}.
\]
Use \eqref{profile} for the lower bound and the sign operator with
$\alpha_j=(1-\eps/w_j)_+$ for the upper. The price is always finite.

For $w_j=1/\log(j+1)$ the price is of order $\eps e^{1/(2\eps)}$ as
$\eps\downarrow0$. Indeed, put $R=e^{1/\eps}$. Each $j+1\le R/e$
contributes at least $\eps^2$ to the sum, while the whole sum is at most
$\eps^2\int_0^R\log^2(R/t)\,dt=2\eps^2R$.

We need a compact set on which \emph{no} price suffices. We shall
assemble it from loops, one for each $n$. An average along the $n$th
loop will be unchanged if we replace its vectors by others supported
on the $n$th component of a disjoint union. The freedom to add positive
frequencies gives us this second description.

The correction of \S\ref{sec:test} lets us choose the dimension before
the number of vectors in Lemma~\ref{compare}, then the alphabet and
sampling torus before the number of states in Lemma~\ref{rule}.
The \hyperref[perms]{second proof} only needs the triples used by the
clocks. For these a count of permutations suffices.

\subsection*{One correction for all earlier vectors}
Write $A_0=\{f\in A:f(0)=0\}$. In the following comparison the inner
product conjugates the second variable, yet the approximant must be
analytic in both. The exceptional set is in the second variable alone.

\begin{lemma}[One dimension for all list lengths]\label{compare}
Given $0<\delta<1$ there is a $d$ such that for every $M$ one can find
$F_1,\ldots,F_M\in A_0^d$ with $|F_c|\le1$ and Borel sets $G_c\subset\T$
with $m(G_c)\ge1-\delta$ and $|F_c|\ge1-\delta$ on $G_c$.
For $c<c'$ there are finite sums $H_{cc'}(z,w)$ of products of
$A_0$ functions of $z$ and $w$, bounded in modulus by one, such that
\begin{equation}\label{compareeq}
 |H_{cc'}(z,w)-\langle F_c(z),F_{c'}(w)\rangle|\le\delta
 \qquad(z\in\T,\ w\in G_{c'}).
\end{equation}
\end{lemma}

\begin{proof}
For any $p\in A^d$ with $\sup_\T|p|\le1$, we can find a column
$U\in A_0^d$ and a polynomial $C(z,w)$ in strictly positive powers of $w$
with coefficients in $X$ such that, averaging in $w$,
\begin{align}
 \E\sup_{z\in\D}|C(z,w)-\langle p(z),U(w)\rangle|
     &\lesssim d^{-1/2},\label{onecorrection}\\
 \E|U|^2=1,\qquad \E(|U|^2-1)^2&\le1/d .\label{walkmoments}
\end{align}
Indeed $\mathcal J(p)\le C_2$ by Proposition~\ref{test} in dimension $d$.
Choose a correction within one of this infimum. As in \S\ref{sec:test},
choose the walk length, approximate the past factors, then take $Q>4$
large. Divide the substituted correction and endpoint $Z$ by $\sqrt d$
to get $C,U$ with error at most $(\mathcal J(p)+2)/\sqrt d$.
Moments through degree four are exact: no nonzero base-$Q$ digit vector
with entries of modulus at most four represents zero. Before substitution
the coordinates are independent, with $\E|Z_i|^2=1$ and
$\E|Z_i|^4\le2$ by pairing phases with their conjugates.
This proves \eqref{walkmoments}.

Pack the vectors already chosen into \emph{one} input. With the cut-offs
of \S\ref{sec:test} put
\[
 p=\sum_{c<c'} h_{r_c}\cdot(F_c\circ\psi_{r_c}^{-1}),\qquad
 (E_cf)(z)=f(\psi_{r_c}(\rho z)).
\]
This finite sum lies in $A^d$ and $|p|\le1$. Take $\rho<1$ close to one
for the finitely many $F_c$, then distinct $r_c$ so large that
$\sup_{\ov\D}|E_cp-F_c|\le d^{-1/2}$ for every $c<c'$:
on $|\zeta|\le\rho$ the selected cut-off tends uniformly to one after
composition with $\psi_{r_c}$, leaving the others total modulus tending
to zero. At the first stage use $p=C=0$ and the same walk for $U$.

Apply \eqref{onecorrection} once. Subtract the value at $z=0$ from
$(E_c C(\cdot,w))(z)$ to obtain $D_c(z,w)$. Since $F_c(0)=0$,
\[
 \begin{split}
  |D_c(z,w)-\langle F_c(z),U(w)\rangle|&\le e(w)\quad(z\in\T),\\
  e(w)&=2\big(\sup_{z\in\D}|C(z,w)-\langle p(z),U(w)\rangle|
                  +d^{-1/2}|U(w)|\big).
 \end{split}
\]
The supremum is taken \emph{inside} the mean in \eqref{onecorrection}.
That is why one continuous $e$ works for every earlier column. Put
$B=1+\big||U|^2-1\big|+e\ge |U|+e$.
By \eqref{onecorrection}--\eqref{walkmoments}, $\E(B-1)\lesssim d^{-1/2}$.
Approximate $B-1$ from above within $d^{-1/2}$ by a real trigonometric
polynomial $\Re P$, where $P$ is analytic and $P(0)$ real. Then
$h=\exp(-P)$ satisfies $|h|\le1/B$ and
\[
 \norm{1-h}_2^2\le2(1-h(0))\le2(\E(B-1)+d^{-1/2}).
\]

Set $F_{c'}=hU$ and $H_{cc'}(z,w)=h(w)D_c(z,w)$. The required norm
bounds and zero constant terms follow. The error in \eqref{compareeq}
is at most $|h|e+|h-\ov h|\,|U|\le e+2|1-h|\,|U|$.
Also $1-|F_{c'}|\le\big||U|-1\big|+|1-h|\,|U|$. On
$G_{c'}=\{B-1+|1-h|^2<\delta^2/100\}$ both errors are at most $\delta$.
Markov's inequality gives $m(G_{c'}^c)\lesssim d^{-1/2}\delta^{-2}$;
choose $d$ once for all stages.
\end{proof}

\subsection*{Stopping at the first mismatch}\label{stopping}
We order the frequencies of a torus by the sign of the last nonzero
entry \cite{AM,LS}. Call an integrable function \emph{strict} if only positive
frequencies occur, excluding the constant. Multiplying a strict function of fresh
coordinates by any bounded Borel function of earlier ones preserves strictness.

Both proofs use the same device. At each of $\ell$ successive pairs of
fresh samples compare two letters. Let $E_i$ mean that the letters agree
and are good. Suppose $H_i$ is a finite sum of products strict in the two
fresh variables, $|H_i|\le1$ and $|1-H_i|\le\theta$ on $E_i$. Stop at
the first mismatch, \emph{counting it}:
\[
 \bar H=\frac1\ell\sum_{i=1}^{\ell}\ind_{E_1\cap\cdots\cap E_{i-1}}H_i .
\]
Counting the mismatch lets the indicator use only earlier letters.
Split it according to the common earlier letters. For
finite alphabets $\bar H$ is again a finite sum of products strict in
both variables. With $r$ initial good matches,
$|\bar H-r/\ell|\le\theta+1/\ell$: at most one term is uncontrolled.

\begin{lemma}[One alphabet for all state counts]\label{rule}
Given $0<\eta<1$, one can fix a finite alphabet and an ordered torus
$D$ before specifying any finite set of states. For each state $c$ there
are Borel maps on $D$: a symbol $s_c$, bad with Haar probability at most
$\eta$, and a vector $P_c$ of length at most one with strict coordinates
in a common finite dimension.
If $s_c(z)=s_c(w)$ is good, then
$|1-\langle P_c(z),P_c(w)\rangle|\le\eta$.
For $c\ne c'$ there is a finite sum $B_{cc'}(z,w)$ of products of
bounded Borel functions strict in their respective variables, with
\begin{equation}\label{segment}
 \operatorname{dist}(B_{cc'},[0,1])\le\eta\quad\text{everywhere},
 \qquad |1-B_{cc'}|\le\eta\quad\text{on equal good outputs}.
\end{equation}
\end{lemma}

\begin{proof}
Take an integer $\ell\ge2/\eta$ and $0<\delta\le\min(\eta/8,\eta/\ell)$.
Apply Lemma~\ref{compare} with this $\delta$. Partition its unit ball
into finitely many Borel cells of diameter at most $\delta$. For a
single circle sample the letter is the cell of $F_c$ on $G_c$, and
bad otherwise. Equal good letters give
$|1-\langle F_c(z),F_{c'}(w)\rangle|\le3\delta$ by the norm and diameter
bounds. For different states this gives $|1-H_{cc'}|\le4\delta$,
where we set $H_{cc'}(z,w):=H_{c'c}(w,z)$ for $c>c'$.

Use $D=\T^\ell$, $P_c(z)=F_c(z_1)$ and the full word as symbol.
It is bad if any letter is bad, with probability at most $\ell\delta$.
For distinct states take the stopped average with $H_i=H_{cc'}(z_i,w_i)$.
Then $4\delta+1/\ell\le\eta$ gives \eqref{segment}.
\end{proof}

\subsection*{Two clocks}\label{rowclocks}
We want a kernel $G$ with two descriptions. Uniform approximation by
sums of products $f(x)g(y)$ will give compactness. Modulo strict functions
of $y$ we want separate kernels on disjoint tori, large on the diagonal
and small in mean square. Two clocks let us change tori at summable cost.

Fix an integer $J\ge4$. Give row $j\ge J$ a clock ticking at
$i/j^2$, $1\le i\le j^2$.
Break ties by increasing row. Its input state is the triple of current
symbols in rows $j-1,j,j+1$, with a separate symbol for absence.
We need the conclusions of Lemma~\ref{rule} with $\eta_j=j^{-4}$
\emph{only for these triples}. The lemma lets us choose all alphabets
first, so the state counts are known. The \hyperref[perms]{permutation
proof} supplies the rules for the triples directly. Fix the same rules
for all runs.

Let $\Omega_n$ carry independent torus samples for the ticks in rows
$J,\ldots,n$, ordered by time (with ties as above) and then letter. Put
$\Omega=\bigsqcup_{n\ge J}\Omega_n$. All runs start alive, with the
same initial symbol in each shared row. At a tick with triple $c$ and
sample $z$, replace just that row's symbol by $s_c(z)$. The run dies
at its first bad output.
Conditioning before each tick bounds the probability of death on any
component by $d_J=\sum_{j\ge J}j^{-2}$.

For two runs $x,y$ put $K_v=0$ unless the tick $v$ is present in both,
both are alive just before it and the input triples agree. In that case
put $K_v=\langle P_c(z),P_c(w)\rangle$ for the common state and fresh
samples. Set $A_j=j^{-2}\sum_{v\text{ in row }j} K_v$.
If $x\in\Omega_r$, $y\in\Omega_n$ and $r\ne n$, then
$A_j(x,y)=0$ for $j\ge\min(r,n)$: the shorter run lacks a neighbour
at its last row and has no later rows. Moreover
\begin{equation}\label{terminal}
 b_n^*:=\int_{\Omega_n}A_n(y,y)\,dy\ge(1-d_J)(1-\eta_n),
 \qquad \sup_x\norm{A_n(x,\cdot)}_{L^2(\Omega_n)}\le1/n .
\end{equation}
On surviving runs $K_v(y,y)=|P_c|^2\ge1-\eta_n$ in row $n$;
elsewhere the diagonal is nonnegative. For fixed $x$
the summands are orthogonal in $y$ by integration in the later fresh
sample, and each has modulus at most one.

The differences $A_j-A_{j+1}$ telescope but need not be small.
We make them summable by adding strict functions of $y$.
Set $R_j=0$ unless both runs contain both rows. Otherwise follow clocks
$j,j+1$, reading states from the full runs. Start $S=R=0$ and update
$S'=S+a$, with $a=1$ in row $j$ and $a=-j^2/(j+1)^2$ in row $j+1$.
Even inside a tie, both completed fractions at time $t$ lie in
$[t-1/j^2,t]$. Their difference times $j^2$ is $S$, so $|S|\le1$.

While the runs agree, $R$ should track the signed time $S$. When the
triples differ we are free to move $R$ towards $S'$: the stopped
average tells us what fraction of the way to go. If either run is
already dead leave $R$ unchanged. Otherwise put
\begin{equation}\label{update}
 R'=\begin{cases}
 R+aK_v &\text{if the triples agree},\\
 R+(S'-R)B_{cc'}(z,w) &\text{if the triples differ}.
 \end{cases}
\end{equation}
Set $R_j=R_{\rm final}/j^2$. Let $D_*$ be the running sum of $4\eta_i$
over ticks in rows $i=j,j+1$. Its total is $4(j^{-2}+(j+1)^{-2})\le1$
since $j\ge4$.
Call the runs synchronised if both live and their symbols match in
these two rows. We claim
\[
 |R|\le2+D_*\quad\text{always},\qquad
 |R-S|\le D_*\quad\text{when synchronised}.
\]
Other rows can end synchronisation but cannot create it. Equal triples
imply prior agreement in \emph{both} rows: this is why we read the
neighbours. Thus $|R'|\le |S|+D_*+1\le2+D_*$. If still synchronised,
the outputs were equal and good, so $|R'-S'|\le D_*+\eta_i$.

For different triples, $|S'-R|\le1+(2+D_*)\le4$. By \eqref{segment}
the update lies within $4\eta_i$ of the segment $[R,S']$, and within
$4\eta_i$ of $S'$ if synchronisation holds afterwards. This proves
both bounds by induction, including the first bad tick. Hence
\begin{equation}\label{telkernel}
 \norm{R_j}_\infty\le3/j^2,\qquad G=A_J-\sum_{j\ge J}R_j,\qquad
 \norm G_\infty\le C_J:=1+3d_J .
\end{equation}

\subsection*{The two descriptions of the kernel}
Let $E$ be the Banach space of bounded Borel functions on $\Omega$ with
nonnegative frequencies on each component, normed by the supremum over
\emph{all} points \cite{LS}. Split $K_v$ by state and vector coordinate:
it is a finite sum of products $f(x)g(y)$ with $f\in E$. Each state
indicator includes survival up to the tick and vanishes on components
without that tick. Inductively $R$ is a finite sum of separated terms
depending only on past samples and component indices. So each correction
$(S'-R)B_{cc'}$, including the indicators, splits into products strict
in \emph{both} variables, thanks to the fresh factors. Thus
\eqref{telkernel} approximates $G$ uniformly by finite sums $f(x)g(y)$
with $f\in E$ and $g$ bounded Borel.

Now fix $y\in\Omega_n$. All $R_j$ with $j\ge n$ vanish. For $j<n$
the first line of \eqref{update}, summed and divided by $j^2$, contributes
$A_j-A_{j+1}$. This holds even if $x$ ends at or before row $j$:
then both terms vanish by the support observation above. The second
line is strict in $y$. Thus on $\Omega\times\Omega_n$, modulo strict
functions of $y$,
\begin{equation}\label{telescope}
 G(x,y)\equiv A_J(x,y)-\sum_{j=J}^{n-1}(A_j-A_{j+1})(x,y)=A_n(x,y).
\end{equation}
The right side is supported on $\Omega_n\times\Omega_n$.

\subsection*{The compact set and the test}
We use the maps $Q_{n,a}$ of Liu and Shen \cite[p.~5]{LS} and a variant
of their $V$. On $\Omega_n=\T^L$ convolve with the product Fej\'er kernel of degree
$a$ per coordinate, then restrict to $(t,t^\Lambda,\ldots,t^{\Lambda^{L-1}})$,
$\Lambda=4a+1$. Call this supremum-norm contraction $Q_{n,a}$. The last
nonzero digit dominates on $[-2a,2a]^L$, so frequencies in $[-a,a]^L$
retain their signs and remain distinct. Thus $E$ maps to analytic
polynomials, strict frequencies remain strict when retained, and
$\norm{Q_{n,a}f}_2\le\norm f_{L^2(\Omega_n)}$ with convergence to
equality by Parseval.

On $\Omega_n^2$ we have $A_n(x,y)=\sum_\nu f_\nu(x)\ov{f_\nu(y)}$,
a finite sum: for each tick and state take the coordinates of $P_c/n$
times the indicators of survival before the tick and of input $c$. Thus
$b_n^*=\sum_\nu\norm{f_\nu}_2^2$. Choose $a_n$ large, then
$0<r_n<1$ close enough to one, so for $Q_n=Q_{n,a_n}$ and
$p_\nu=Q_n f_\nu$,
\begin{equation}\label{diag}
 \left|\int_\T\sum_\nu p_\nu(r_nt)\ov{p_\nu(t)}\dm(t)-b_n^*\right|\le1/n .
\end{equation}
Put
\[
 g_{n,t}(x)=Q_n(G(x,\cdot))(t),\qquad u_{n,t}(x)=Q_n(A_n(x,\cdot))(t).
\]
Both are $E$-valued trigonometric polynomials in $t$: each coefficient
is a uniform limit of elements of $E$. The $g_{n,t}$ together are
totally bounded. Indeed, one uniform approximation of $G$ by a finite
sum $\sum f_i(x)g_i(y)$ works for \emph{all} $n,t$ by contractivity
of $Q_n$. The resulting vectors form a bounded subset of
$\operatorname{span}\{f_i\}$.

For each fixed $r_n$, choose a distinct late cut-off index $k_n$ with
$\sup_{|z|\le r_n}|1-h_{k_n}(\psi_{k_n}(z))|\le1/n$. Define
\[
 Vf=\sum_{n\ge J}h_{k_n}\cdot((Q_nf)\circ\psi_{k_n}^{-1}),\qquad
 K=\ov{\{Vg_{n,t}/C_J:n\ge J,\ t\in\T\}}^{\,\norm{\cdot}} .
\]
Since $\sum|h_n|\le1$ with locally uniform tails, $V:E\to X$ is a
contraction. Thus $K$ is norm-compact, and \eqref{telkernel} puts it in $B_X$.

\subsection*{The functional and its diagonal}
Only now choose an operator $T$ on $X$. Set
$z_n(t)=\psi_{k_n}(r_nt)$ and
\[
 D_n(T)=\int_\T(TVg_{n,t})(z_n(t))\dm(t).
\]
Evaluation at a point of $\D$ has norm one and $Vg_{n,t}/C_J\in K$. Hence
\begin{equation}\label{F1}
 |D_n(T)|\le\sup_{t\in\T}\norm{TVg_{n,t}}_\infty
          \le C_J\sup_{f\in K}\norm{Tf}_\infty .
\end{equation}
The correction is invisible:
\begin{equation}\label{F2}
 D_n(T)=\int_\T(TVu_{n,t})(z_n(t))\dm(t).
\end{equation}
Indeed $Q_n$ preserves strictness, so by \eqref{telescope} the difference
$g_{n,t}-u_{n,t}$ is a sum of $t^s e_s$ with $s>0$, $e_s\in E$.
Even after applying $TV$, each $t^s(TVe_s)(z_n(t))$ is analytic for
$|t|<1/r_n$ and vanishes at zero. Its circle mean is zero.

Write $E(\Omega_n)$ for the functions in $E$ supported on $\Omega_n$.
By \eqref{terminal}, the support of $A_n(\cdot,y)$ for $y\in\Omega_n$
and both contractions of $Q_n$,
\begin{equation}\label{F3}
 u_{n,t}\in B_{E(\Omega_n)}\quad(t\in\T),\qquad
 \sup_x\left(\int_\T|u_{n,t}(x)|^2\dm(t)\right)^{1/2}\le\frac1n .
\end{equation}

Since $u_{n,t}$ is supported on $\Omega_n$ and $Q_n$ commutes with
conjugation,
\[
 (Vu_{n,t})(z_n(t))=h_{k_n}(z_n(t))\sum_\nu p_\nu(r_nt)\ov{p_\nu(t)} .
\]
The sum has modulus at most one by contractivity on $A_n$ in both
variables and the maximum principle. The cut-off costs at most $1/n$.
Thus \eqref{F2}, \eqref{diag} and \eqref{terminal} give
\begin{equation}\label{F4}
 \liminf_n\Re D_n(I)\ge1-d_J .
\end{equation}

\subsection*{Who cannot see the diagonal}\label{weakgap}
Let $T$ be weakly compact. Choose $t_n$ maximising $\norm{TVu_{n,t}}$
and put $v_n=u_{n,t_n}$. By \eqref{F2} and \eqref{F3},
$|D_n(T)|\le\norm{TVv_n}$ and $v_n\in B_{E(\Omega_n)}$.
Disjoint supports make $\Psi c=\sum_nc_nv_n$ a contraction $c_0\to E$.
By Gantmacher's theorem $R=TV\Psi$ has weakly compact adjoint into
$\ell^1$. By Eberlein--\v{S}mulian and Schur, $R^*(B_{X^*})$ is relatively
norm-compact. Its coordinates tend uniformly to zero:
$\norm{Re_n}=\norm{TVv_n}\to0$.

Now \eqref{F4} and \eqref{F1} applied to $I-T$ give
\[
 1-d_J\le\liminf_n|D_n(I-T)|\le(1+3d_J)\sup_{f\in K}\norm{Tf-f}_\infty .
\]
Since $d_J\le\int_{J-1}^\infty t^{-2}\dt=1/(J-1)$, the gap is at least
$(1-d_J)/(1+3d_J)\ge(J-2)/(J+2)$, proving \eqref{witness}.\hfill$\square$

\subsection*{A second proof: let the permutations disagree}\label{perms}
A clock reads just three symbols. For these triples we use the
permutation inversions and telescoping comparison of \cite[\S2]{Sz},
which build on Liu and Shen's collision argument \cite[Lemma~2]{LS}.
One inversion gives a positive power in each variable.
We need a list of inversions because a single monomial can be anywhere
on the circle off a match. The stopped average keeps us near $[0,1]$.
No symbol is bad, so no run dies.

Fix all alphabets first. In row $j$ write $s=j+256$ and put
$\ell=\ell_j=2s^4$, $q=q_j=32s^4$, $N=N_j=s^{64}$.
A symbol consists of $2\ell$ letters in $\{1,\ldots,q\}^N$.
Adjoin a separate symbol for absence. Assign to each triple $c$ a list
$(\sigma_{c,a})_{a=1}^{2\ell}$ of permutations of $1,\ldots,N$, any two
lists differing in at least $\ell$ places. Each choice excludes at most
$2^{2\ell}(N!)^\ell$ of the $(N!)^{2\ell}$ lists (choose $\ell$ places
containing all disagreements, then their entries). Greedy choice gives $(N!/4)^\ell$
or more, enough since the number of triples is at most
\[
 (1+q_{j+1}^{\,2\ell_{j+1}N_{j+1}})^3
 \le s^{48\ell N}\le(N!/4)^\ell ,
\]
since $q_{j+1}\le s^5$, $\ell_{j+1}N_{j+1}/(\ell N)\le e^{68/s}<3/2$
and $N!\ge(N/e)^N$.

At a tick read $z\in\T^{2\ell}$ in order. Letter $a$ of $s_c(z)$ is
\[
 L_{c,a}(z)=\big([z_a^{\sigma_{c,a}(p)}]_q\big)_{p=1}^N ,
\]
where $[\,\cdot\,]_q$ numbers the $q$ equal half-open arcs.
Take $P_c(z)=z_1$. For the same triple, equal outputs give
$|1-z_1\ov{w_1}|\le2\pi/q<j^{-4}$ by the position of power one in the first letter.

For $c\ne c'$ use the first $\ell$ places $a_1<\cdots<a_\ell$ where
the permutations differ. At $a=a_i$ write $\sigma=\sigma_{c,a}$,
$\tau=\sigma_{c',a}$. An inversion of $\tau\sigma^{-1}$ gives $p,b$
with $\sigma(p)>\sigma(b)$ and $\tau(p)<\tau(b)$. If the letters agree,
both ratios below are within $2\pi/q$ of one. Divide them:
\[
 H_i=\frac{z_a^{\sigma(p)}/w_a^{\tau(p)}}{z_a^{\sigma(b)}/w_a^{\tau(b)}}
     =z_a^{\sigma(p)-\sigma(b)}w_a^{\tau(b)-\tau(p)} .
\]
Both powers are positive and $|1-H_i|\le4\pi/q$ on a match.
The \hyperref[stopping]{stopped average} over these places gives
\eqref{segment}, since $4\pi/q+1/\ell<j^{-4}$.

This supplies everything used in \hyperref[rowclocks]{``Two clocks''}.
Now $A_n(y,y)=1$ on $\Omega_n$, so $b_n^*=1$. By \eqref{diag} and
the cut-off estimate, $|D_n(I)-1|\le2/n$. As before $D_n(T)\to0$ for
weakly compact $T$. Apply \eqref{F1} to $I-T$:
\[
 \sup_{f\in K}\norm{Tf-f}_\infty\ge\frac{1}{1+3d_J}
 \ge\frac{J-1}{J+2}\qquad(T\text{ weakly compact}).
\]
At $J=64$ this gives $63/66$.\hfill$\square$

\subsection*{A rate for finite rank}
The coefficient estimate in \eqref{F3} gives a rate for both
constructions by the usual Hilbert space trace bound:
\begin{equation}\label{rate}
 |D_n(T)|\le\frac{\sqrt{\rank T}\,\norm T}{n}\qquad(T\in\FF(X)).
\end{equation}
Write $u_{n,t}=\sum_{k\in\Z}t^ke_k$, a finite sum with $e_k\in E$, and put
$a_k(t)=(TVe_k)(z_n(t))$ and $\phi_k(t)=t^{-k}$. Let $P$ be the
orthogonal projection of $L^2(m)$ onto the functions
$t\mapsto(Tf)(z_n(t))$, $f\in X$; its rank is at most $\rank T$.
Read \eqref{F2} as a trace: with inner products linear in the first variable,
$D_n(T)=\sum_k(a_k,\phi_k)=\sum_k(a_k,P\phi_k)$.
The Cauchy--Schwarz and Bessel inequalities give
\[
 |D_n(T)|^2\le\sum_k\norm{a_k}_2^2\,\sum_k\norm{P\phi_k}_2^2
 \le\rank T\cdot\sup_{t\in\T}\sum_k|a_k(t)|^2 .
\]
By Parseval and \eqref{F3}, $\sup_x\sum_k|e_k(x)|^2\le n^{-2}$.
Thus $c\mapsto\sum_k c_k e_k$ has norm at most $1/n$ from $\ell^2$ to
$E$. Follow it by $TV$ and evaluation at $z_n(t)$ to get
$(\sum_k|a_k(t)|^2)^{1/2}\le\norm T/n$, proving \eqref{rate}.

The $n$th loop $K_n=\{Vg_{n,t}/C_J:t\in\T\}$ spans a finite-dimensional
space. For the permutation rule, combine \eqref{F1} on this loop alone
with $|D_n(I)-1|\le2/n$ and \eqref{rate}. For every $n\ge J$ and $T\in\FF(X)$,
\[
 \sup_{f\in K_n}\norm{Tf-f}_\infty\ge
 \frac1{C_J}\left(1-\frac{2+\sqrt{\rank T}\,\norm T}{n}\right).
\]
Thus if $\sqrt{\rank T_n}\,\norm{T_n}=o(n)$, the error on $K_n$ is at
least $1/C_J-o(1)$. For the Brownian rule \eqref{F4} gives
$(1-d_J)/C_J-o(1)$ in the same way.

\subsection*{What follows from Liu and Shen's averages?}\label{treecomparison}
Liu and Shen \cite{LS} prove failure of the AP for $X$ and of the
uniform approximation property for $A$. Their tree averages also give
failure of the CAP. The extra step is an estimate on a whole level for
a compact operator. Neither proof of Theorem~\ref{compact} above uses it.

\smallskip
\noindent\textit{The levels.}
We work directly with functions on Liu and Shen's tree tori $\Omega_k$
\cite[``A tree average'']{LS}. On their disjoint union let $Y$ be the bounded
Borel functions with supremum norm and $Z$ the closure of the functions
strict on all sufficiently late components. For $E$ we can use just the
functions strict on every component: all first factors below lie in
this subspace of Liu and Shen's analytic space. Include the one-vertex
tree at depth zero; it plays no role in the limiting tests.
Write $f\otimes g$ for $\phi\mapsto\phi(g)f$ on $Y^*$ and take closures
in operator norm. Modulo the closed span of $E\otimes Z$, the averages
$A_j=2^{-j}\sum_{|v|=j}K_v$ have successive differences of norm at most
$8\,2^{-j}$, the equal-weight case of \cite[(6)]{LS}. The companion
uses their labels at $J=0$ and a polynomial collision multiplier with
parameter $1-30/q_\ell$ in place of their rational one with $1-24/q_\ell$,
where $q_\ell=1024\cdot4^\ell$ is the field size at depth $\ell$.
It constructs a compact representative $G_0:Y^*\to E$ and corrections
$B_j^0\in E\otimes Z$ with $\norm{G_0-A_j-B_j^0}\le16\,2^{-j}$.
Every representative $G$ is compact since $G-G_0$ is a norm limit
of finite-rank maps. Put $B_j=B_j^0+G-G_0$.

\smallskip
\noindent\textit{The tests.}
On $\Omega_k$ choose $Q_k=Q_{k,a_k}$ as above. For $j\le k$ the Gram
expansion $A_j=\sum_\nu f_\nu\otimes\ov{f_\nu}$ has diagonal one there.
By Parseval choose $a_k$ so that $\sum_\nu\norm{Q_k f_\nu}_2^2$ differs
from one by less than $1/(k+1)$ for all these finitely many levels.
Write $q_k(s)g=(Q_kg)(s)$ and $u_{j,k}(s)=A_jq_k(s)$.

Following \cite[(2), (3)]{LS}, use cut-offs $h_k$ and translated Fej\'er
windows $W_k$. Put $d\nu_k=W_k\dm$ and $m_k=d_k\deg Q_k$, where
$\deg Q_k$ is the largest absolute frequency in the restricted box.
The map $t\mapsto t^{d_k}$ sends $\nu_k$ to Haar probability $m$
since $\deg W_k<d_k$. Multiply the local polynomials
$(Q_k f)(t^{d_k})$ and $t^{m_k}(Q_k g)(t^{d_k})$ by $h_k$ and sum over
$k$ to obtain their contractions $V:E\to X$ and $L:Y\to X$, respectively.
For $F:Y^*\to X$ bounded and linear, put
\[
 \tau_k(F)=\lim_{r\to\mathcal U}\int_\T \bar t^{\,m_k}
   \big[F(\operatorname{ev}_{\rho_rt}\circ L)\big](\rho_rt)\,d\nu_k(t),
 \qquad \rho_r=1-1/(r+1),
\]
using one free ultrafilter on $\mathbb N$. Thus $\norm{\tau_k}\le1$.
On $f\otimes g$ the ordinary limit gives the Taylor test \cite[(3)]{LS}
on $f\,Lg$: only its first $m_k+d_k$ Taylor coefficients enter.

For fixed $k$, the norm of the difference between either packed evaluation
and its $k$th local evaluation at $z$ is at most
$\min(2,2|1-h_k(z)|)$ by \cite[(2)]{LS}. Its majorant has boundary
$\nu_k$-mean tending to zero. At fixed $k$ the local polynomials converge
in dual norm as the radius tends to one. Thus by dominated convergence,
choosing $r_k$ sufficiently far along $\mathcal U$ for each fixed $F$,
we may replace the second evaluation by $t^{m_k}q_k(t^{d_k})$.
The modulation cancels. In particular for bounded $R:E\to X$ and fixed $j$,
\[
 \tau_k(RA_j)=\int_\T (R u_{j,k}(t^{d_k}))(\rho_{r_k}t)\,d\nu_k(t)+o(1).
\]
For $R=V$ also replace the first evaluation, at the same radii.
The power map and the Gram calculation give $\tau_k(VA_j)\to1$.
For an eventually strict second factor the local integral is zero for
large $k$: each positive power of $t^{d_k}$ shifts the whole window
past frequency zero. Contractivity gives $\tau_k(RB_j)\to0$ by closure.
Since $A_j+B_j\to G$ in norm, $\tau_k(VG)\to1$.

\smallskip
\noindent\textit{The compact-operator estimate.}
Here is the implication from these data. For $k\ge j$ and fixed $x$,
each of the $2^j$ terms of $2^j A_j(x,\cdot)$ on $\Omega_k$ has
modulus at most one. In the tree order, $K_v(x,y)$ is a function of
preceding coordinates times the conjugate of the fresh coordinate
at $v$. Integration in the later of two such coordinates gives
orthogonality. Contractivity of $Q_k$ in the supremum and $L^2$ norms gives
\[
 \norm{u_{j,k}(s)}\le1,\qquad
 \sup_x\int_\T |u_{j,k}(s)(x)|^2\dm(s)\le2^{-j}.
\]
It follows that $\int_\T|\ell(u_{j,k}(s))|\dm(s)\le2^{-j/2}\norm\ell$
for every $\ell\in E^*$. Indeed multiply $u_{j,k}$ by a measurable
scalar of modulus at most one making its pairing with $\ell$ nonnegative,
and bound the norm of the integral by testing at every $x$.

Now let $T$ be compact and $R=TV$. For $\delta>0$, compactness of
$\ov{R(B_E)}$ gives $\phi_1,\ldots,\phi_r\in X^*$ with
$\norm z\le\delta+\max_i|\phi_i(z)|$ there. At fixed $j$ the window formula gives
\[
 |\tau_k(RA_j)|\le\int_\T\norm{Ru_{j,k}(s)}\dm(s)+o(1)
 \le\delta+2^{-j/2}\sum_{i=1}^r\norm{\phi_i R}+o(1).
\]
Choose the family first, then $j$ large, then let $k$ tend to infinity.
Since $\norm{R(G-A_j-B_j)}\to0$, we get $\tau_k(TVG)\to0$.
Thus $\norm{VG-TVG}\ge1$. This gives a gap of one against compact
$T$ on the unnormalised compact set $\ov{VG(B_{Y^*})}\subset\norm G B_X$.
The finite norming family used here requires norm compactness.

\smallskip
\noindent\textit{A different use of the tree.}
The companion also gives a direct tree proof for weakly compact $T$.
For component depths $r,n\ge J$ it keeps the pairs
$\min(r,n)\ge j$, $\max(r,n)>j$ in the recursion at level $j$.
This includes $r>j=n$, which \cite{LS} can discard in the quotient.
The missing-child symbol distinguishes absence on either side.
Telescoping leaves a diagonal supported on disjoint components, so
the $c_0$ argument above applies. The gap is
$1/(1+16\,2^{-J})$, in particular $16/17$ at $J=8$.

\subsection*{Two translations}
For a compact set $K$ in a Banach space the Kolmogorov and the linear
$n$-widths are \cite{Pi}
\[
 d_n(K)=\inf_{\dim L\le n}\,\sup_{x\in K}\operatorname{dist}(x,L),\qquad
 \delta_n(K)=\inf_{\rank T\le n}\,\sup_{x\in K}\norm{x-Tx}.
\]
Return to the opening argument. Finite nets give $d_n(K)\to0$.
Kadets--Snobar gives $\delta_n\le(1+\sqrt n)d_n$. For $K$ from
Theorem~\ref{compact} with gap $c$, we have $\delta_n(K)\ge c$,
hence $d_n(K)\ge c/(1+\sqrt n)$.

In the language of Banach algebras, the algebra of compact operators on
$X$ has no bounded left approximate identity (cf.~Dixon \cite{Dixon}).
Such a net $(e_\alpha)$
would satisfy $e_\alpha x\to x$ for every $x\in X$ (apply it to rank-one
operators), hence uniformly on compact sets, since it is bounded.

\section{How far does the price travel?}\label{sec:other}

\subsection*{The same price in other spaces}
The lower bounds pass to larger spaces. For the image estimate the
inputs must still come from the embedded copy.
A \emph{retract} of a Banach space $Y$ onto $X$ with constant $D$ is a
pair of operators $j:X\to Y$ and $q:Y\to X$ with $qj=I$, $\norm j\le1$
and $\norm q\le D$. Any pair with $qj=I$ becomes one after rescaling,
with $D=\norm j\,\norm q$. The retract is \emph{contractive} if $D=1$.

\begin{lemma}[Transfer]\label{transfer}
Let $(j,q)$ be a retract of $Y$ onto $X$ with constant $D$. Put
$y_i=ju_i$ and $K_Y=j(K)$, with $K$ from Theorem~\textup{\ref{compact}}
for the gap $c$.
\begin{enumerate}
\item[\textup{(a)}] $D^{-1}\sum_i|c_i|\le\norm{\sum_ic_iy_i}\le\sum_i|c_i|$
for finite sums.
\item[\textup{(b)}] For $S\in\ov{\FF(Y)}$ put
\[
 H_i(S)=\sup_{x\in B_X,\,t\ge0}(t-D\norm{Sjx-ty_i})_+ .
\]
Then $\norm{H(S)}_2\le C_1D\norm S$. In particular this bounds the
$\ell^2$ norm of $(1-D\norm{Sy_i-y_i})_+$.
For $n\ge1$ and $0\le\eps\le1/D$,
\[
 \frac{(1-D\eps)\sqrt n}{C_1D}\le
 \inf\big\{\norm S:S\in\FF(Y),\ \max_{i\le n}\norm{Sy_i-y_i}\le\eps\big\}
 \le D(1-\eps)\sqrt n .
\]
\item[\textup{(c)}] $K_Y$ is a norm-compact subset of $B_Y$, and every
$S$ uniformly approximable there by weakly compact operators satisfies
$\sup_{y\in K_Y}\norm{Sy-y}\ge c/D$. In particular $Y$ fails the
compact approximation property.
\end{enumerate}
\end{lemma}

\begin{proof}
Apply $q$ for (a). Pull $S$ back to $qSj$: this preserves finite
rank, its norm closure and weak compactness. We have
$\norm{qSj}\le D\norm S$ and
$\norm{qSjx-f}\le D\norm{Sjx-jf}$.
Taking $f=tu_i$ gives $H_i(S)\le G_i(qSj)$; taking $f=x\in K$
gives (c) for weakly compact maps, and uniform limits preserve the gap.
For the upper bound
push the sign operator forward to $jT_\alpha q$, taking
$\alpha_i=1-\eps$ for $i\le n$ and zero otherwise.
\end{proof}

\begin{corollary}[Polydisc]\label{polydisc}
For every $n\ge1$, $H^\infty(\D^n)$ fails the compact approximation
property. The compact obstruction, \eqref{profile} and the finite-list
prices hold with the same constants. The image estimate holds with
the supremum restricted to the first-coordinate copy of $B_X$.
\end{corollary}

\begin{proof}
The contractions $Jf(z_1,\ldots,z_n)=f(z_1)$ and $Rg(z)=g(z,0,\ldots,0)$
satisfy $RJ=I$. Thus $JR$ projects onto an isometric copy of $X$ with
norm one. Apply Lemma~\ref{transfer} with $D=1$.
\end{proof}

\begin{corollary}\label{spaces}
Each of the following spaces admits a contractive retract onto $X$.
Thus each has the compact obstruction of Theorem~\textup{\ref{compact}},
the fixed-input estimate \eqref{profile} and the finite-list prices of
Theorem~\textup{\ref{main}}, with the same constants.
\begin{enumerate}
\item[\textup{(i)}] $H^\infty(B_E^\circ)$ for the open unit ball
$B_E^\circ$ of any nonzero complex Banach space $E$, in particular
for Euclidean balls.
\item[\textup{(ii)}] $H^\infty(\Omega)$ for every convex domain
$\Omega\subsetneq\C^d$, $d\ge1$.
\item[\textup{(iii)}] The space $\mathfrak H^\infty$ of Dirichlet series
$\sum_na_nn^{-s}$ converging absolutely in some right half-plane and
extending to bounded analytic functions on $\Re s>0$, with the supremum
norm there \cite{HLS}.
\item[\textup{(iv)}] The multiplier algebra of the Drury--Arveson space
on the unit ball of $\C^d$, $d\ge1$ \cite{Ar}.
\item[\textup{(v)}] The bidual of the disc algebra, and the duals of $X$
of even order.
\end{enumerate}
\end{corollary}

\begin{proof}
Use one free ultrafilter on $\mathbb N$ for all limits denoted by
$\lim_{\mathcal U}$. Pointwise limits along it of uniformly bounded
holomorphic functions are holomorphic by Montel's theorem.

(i) Choose $e\in E$ and $e^*\in E^*$ of norm one with $e^*(e)=1$. Put
$jf=f\circ e^*$ and $(qF)(z)=F(ze)$.

(ii) For bounded $\Omega$ one can use a complex geodesic and its left
inverse \cite{Le1,Le2}. Here is an argument for all $\Omega$.
Choose $a\in\Omega$ and a nearest point $b$ of its complement.
Then $\chi(z)=a+z(a-b)$ maps $\D$ into $\Omega$. Choose a complex affine
support $L$ with $L(b)=0$, $\Re L>0$ on $\Omega$. Since the disc of
centre $L(a)$ and radius $|L(a)|$ lies in the right half-plane,
$L(a)>0$; normalise it to $1/2$. Thus $L(\chi(z))=(1+z)/2$.

Repeat one function at every scale of \S\ref{sec:test}:
\[
 Rf=\sum_r h_r\cdot(f\circ\psi_r^{-1}),\qquad
 jf=Rf\circ\phi^{-1}\circ L,\qquad
 (qF)(z)=\lim_{\mathcal U} F(\chi(\psi_r(z))).
\]
These are contractions. As $(Rf)\circ\psi_r\to f$ locally uniformly and
$\psi_r^{-1}\phi^{-1}L\chi\psi_r(z)=\phi^{-1}(\phi(z)/(1+s_r\phi(z)))\to z$,
we get $qj=I$.

(iii) Put $(jf)(s)=f(2^{-s})$. To retain just the powers of two,
average over the periods of $jf$.
For $\tau=2\pi/\log 2$ set
\[
 (qF)(2^{-s})=\lim_{\mathcal U}\frac1N\sum_{k=0}^{N-1}F(s+ik\tau).
\]
Translation by $i\tau$ changes the average by at most $2\norm F/N$,
so the limit descends to the punctured disc. The puncture is removable,
$\norm q\le1$ and every average fixes $jf$.

(iv) Restriction to the first coordinate disc is contractive since
the multiplier norm dominates the supremum norm. Conversely
$(jf)(z)=f(z_1)$ is a contractive multiplier for $f\in B_X$:
its Pick kernel factors as
\[
 \frac{1-f(z_1)\ov{f(w_1)}}{1-z_1\ov{w_1}}
 \left(1+\frac{\sum_{j>1}z_j\ov{w_j}}{1-\langle z,w\rangle}\right).
\]
Both factors are positive by the disc and Drury--Arveson kernels.

(v) Take $jf$ to be the weak-star limit along $\mathcal U$ in $A^{**}$
of $f(r_k\,\cdot\,)$, where $r_k\uparrow1$. Set $(qZ)(z)=Z(\mathrm{ev}_z)$.
Evaluation is norm-holomorphic as in \S\ref{sec:test}, and $qjf=f$.
Likewise a contractive retract $(j,q)$ of $Y$ lifts to $Y^{**}$:
embed $jf$ canonically and send $Z$ to $z\mapsto Z(\mathrm{ev}_z\circ q)$.
Start with $Y=X$ and iterate.
\end{proof}

Failure of the AP alone follows already from the retracts and \cite{LS}.

\subsection*{When rank helps, and when it cannot}
For $(u_j)$ extra rank saves at most a constant factor. The classical
lacunary example below illustrates how it can save a factor of order
$\sqrt n$ on a different list. Recall that the Fej\'er means
$\sigma_m$ of \S\ref{sec:operators} are contractions on $X$.

\begin{proposition}\label{lacunary}
Let $n\ge1$ and $N=2^n$.
\begin{enumerate}
\item[\textup{(i)}] Every operator on $X$ of rank at most $n$ that fixes
$z^2,z^4,\ldots,z^{2^n}$ has norm at least $\sqrt n/2$.
\item[\textup{(ii)}] The de la Vall\'ee Poussin operator
$2\sigma_{2N-1}-\sigma_{N-1}$ fixes every polynomial of degree at most
$N$, has rank at most $2N$ and norm at most $3$.
\end{enumerate}
\end{proposition}

\begin{proof}
(i) Such a $P$ has range spanned by the $n$ monomials. On $A$, average
$U_\theta^{-1}PU_\theta$ over the rotations $U_\theta f(z)=f(e^{i\theta}z)$.
Only diagonal entries survive, giving the Paley projection
$Qf=\sum_{k=1}^n\hat f(2^k)z^{2^k}$ with $\norm Q\le\norm P$.
Put $b=n^{-1/2}$ and use a pair of Rudin--Shapiro type:
\[
 A_0=0,\quad B_0=z,\qquad
 A_{k+1}=A_k+b\,z^{2^k}B_k,\quad B_{k+1}=z^{2^k}B_k-b\,A_k .
\]
On $\T$ the parallelogram law gives
$|A_{k+1}|^2+|B_{k+1}|^2=(1+b^2)(|A_k|^2+|B_k|^2)$. By induction $A_k$
and $B_k$ vanish at zero and have degree at most $2^k$, the coefficient
of $B_k$ at $2^k$ is one, and those of $A_k$ at $2,4,\ldots,2^k$ all
equal $b$. Hence $\norm{A_n}_\infty\le(1+1/n)^{n/2}<2$ and
$(QA_n)(1)=nb=\sqrt n$, so $\sqrt n\le2\norm P$.

(ii) The multiplier is $1$ for $k\le N$, then $2-k/N$ for $N\le k<2N$,
then zero. Contractivity of the two means gives the norm bound.
\end{proof}

In the disc algebra every fixed finite list admits arbitrarily good
approximation by Fej\'er means. Specify the rank bound first, however,
and radial dilates of our list recover the full lower bound in the limit.

\begin{corollary}\label{uap}
Let $n,r\ge1$, $0\le\eps<1$ and $\lambda<(1-\eps)\sqrt n/C_1$. For all
$s<1$ close enough to one, the dilates $p_j(z)=u_j(sz)$, $j\le n$, are
linearly independent elements of $B_A$, and every operator $T$ on $A$
with $\rank T\le r$ and $\max_{j\le n}\norm{Tp_j-p_j}\le\eps$ satisfies
$\norm T>\lambda$.
\end{corollary}

\begin{proof}
Independence follows by analytic continuation. Suppose the norm bound
fails for $T_k$ at $s_k\uparrow1$. As in Corollary~\ref{spaces}, take
$Sf=\lim_{\mathcal U}T_k(f(s_k\,\cdot\,))$ pointwise. Then $S$ acts on
$X$ with $\norm S\le\lambda$ and $\norm{Su_j-u_j}\le\eps$ for $j\le n$.
Rank cannot jump up: for any $r+1$ inputs choose a unit vector of
coefficients giving a relation among their images at each $k$.
Its ultralimit is a unit vector giving a relation for $S$. Thus
\eqref{profile} gives $(1-\eps)\sqrt n\le C_1\lambda$, a contradiction.
\end{proof}

The \emph{uniform approximation property} \cite{PR} asks to fix every
$n$-dimensional subspace at rank $k(n)$ or less with uniformly bounded
norm. Liu and Shen \cite{LS} proved its failure for $A$, answering the
disc-algebra part of Lindenstrauss's Question~8 \cite{Li}. The
quantitative conclusion concerns each prescribed cap $r\ge n$.
At $\eps=0$, take the supremum over $n$-dimensional subspaces of $A$
of the infimum of the norms of operators of rank at most $r$ fixing
the subspace. Corollary~\ref{uap} and \cite{KS} put this supremum
between $\sqrt n/C_1$ and $\sqrt n$. The dilates may depend on $r$.

\subsection*{Points and a box}
Put $b_j=2^{-j}/\sqrt2$ and
\[
 K_{\rm pts}=\{0\}\cup\{b_ju_j:j\ge1\},\qquad
 K_{\rm box}=\Big\{\sum_{j\ge1}(s_j+it_j)u_j:\
   s_j,t_j\in\R,\ |s_j|,|t_j|\le b_j\Big\}.
\]
The summable tails give two norm-compact subsets of $B_X$.
The box is convex and contains the points. Its first $m$-coordinate
box is given by $s_j=t_j=0$ for $j>m$. For $\eps>0$ let $n(\eps)$ count
the $j$ with $b_j\ge2\eps$. Thus $n(\eps)>\log_2(1/(8\eps))$, and
$n(\eps)\le\log_2(1/\eps)$ if $\eps\le1$.

\begin{theorem}\label{box}
\begin{enumerate}
\item[\textup{(a)}] \emph{Linear maps.} For $\eps>0$ and $K=K_{\rm pts}$
or $K_{\rm box}$,
\[
 \frac{\sqrt{n(\eps)}}{2C_1}\le
 \inf\big\{\norm T:T\in\FF(X),\ \sup_{x\in K}\norm{Tx-x}\le\eps\big\}
 \le\sqrt{n(\eps)+3}.
\]
\item[\textup{(b)}] \emph{Points.} For every $N\ge1$ the map
$F_N(x)=\sum_{j\le N}(b_j-\norm{x-b_ju_j})_+u_j$ is $1$-Lipschitz on $X$,
takes values in the real span of $u_1,\ldots,u_N$ and satisfies
$\norm{F_N(x)-x}\le b_{N+1}$ on $K_{\rm pts}$.
\item[\textup{(c)}] \emph{Box.} Let $F:X\to X$ be $L$-Lipschitz with
range in a finite-dimensional subspace. For $m\ge1$ and $\eps\ge0$,
if $F$ moves each point of the first $m$-coordinate box by at most
$\eps$, there is $T\in\FF(X)$ with
\begin{equation}\label{boxdiff}
 \norm T\le L,\qquad\norm{Tu_j-u_j}\le\eps/b_j\quad(j\le m).
\end{equation}
Consequently, for error at most $\eps>0$ on $K_{\rm box}$,
$L\ge\sqrt{n(\eps)}/(2C_1)$.
\end{enumerate}
\end{theorem}

\begin{proof}
(a) For $k=n(\eps)+3$ the sign operator with weights $\ind_{\{j\le k\}}$
truncates the box at cost at most $\sqrt k$ and error at most
$\sum_{j>k}\sqrt2\,b_j=2^{-k}<\eps$. Conversely, error $\eps$ on the
points gives $\norm{Tu_j-u_j}\le\eps/b_j\le1/2$ for $j\le n(\eps)$;
apply \eqref{profile}.

(b) We use the disjoint tents of Petrova and Wojtaszczyk
\cite[Lemma~4.1 of v1]{PW}. The centres $x_j=b_ju_j$ have mutual
distances $b_i+b_j$, so the open balls are disjoint.
Each tent is $1$-Lipschitz. For $x,x'$ in
different tents the heights add up to
$\norm{x_i-x_j}-\norm{x-x_i}-\norm{x'-x_j}\le\norm{x-x'}$.
Finally $F_N$ fixes $0,x_1,\ldots,x_N$ and vanishes at $x_j$ for $j>N$.

(c) Let $V$ be the complex span of the range. On any finite-dimensional
real subspace $H$ containing $u_j,iu_j$ for $j\le m$, smooth $F|_H$
within $\eta$ by convolution with a probability density of small support.
Average its derivative over the first $m$-coordinate box with normalised
Lebesgue measure. The resulting $A_H:H\to V$ has norm at most $L$.
Integration in $s_j$ replaces the derivative along $u_j$ by the
difference across opposite faces divided by $2b_j$. The faces differ
by $2b_ju_j$, so $\norm{A_Hu_j-u_j}\le(\eps+\eta)/b_j$; likewise for
$iu_j$.

Set $A_H=0$ off $H$. By compactness of $\prod_{x\in X}L\norm x B_V$,
take a pointwise cluster point $A$ as $H$ increases and $\eta\downarrow0$.
It is real-linear: any finite set of arguments eventually lies in $H$.
Then $Tx=(Ax-iA(ix))/2$ gives \eqref{boxdiff}. For the last assertion
apply \eqref{profile} with $m=n(\eps)$ if this is positive.
\end{proof}

Both linear costs grow like $\sqrt{\log(1/\eps)}$ as $\eps\downarrow0$.
For Lipschitz maps of finite-dimensional range the growth persists on
the box and disappears on the points. The averaging in (c) is related
to the lifting in Godefroy and Kalton \cite[Proposition~4.7]{GK}.
Their Theorem~5.3 gives the equivalence of the Lipschitz BAP and
the BAP with the same constant. Here the errors on a single box
give the separate bounds $\eps/b_j$ in \eqref{boxdiff}.

Cohen, DeVore, Petrova and Wojtaszczyk \cite{CDPW} measure numerically
stable reconstruction as follows. Let $K$ be compact, $k\ge1$ and
$\gamma\ge1$. Put
\[
 \bar\delta_{k,\gamma}(K)=\inf_{a,M}\,\sup_{x\in K}\norm{x-M(a(x))},
\]
over all encoders $a:X\to\R^k$ and decoders $M:\R^k\to X$ that are
$\gamma$-Lipschitz for the same choice of norm on $\R^k$. Let
$\delta^*_{k,\gamma}(K)$ be the same quantity for encoders defined
only on $K$.

\goodbreak
\begin{proposition}\label{encdec}
Let $\gamma\ge1$.
\begin{enumerate}
\item[\textup{(a)}] Let $\eps>0$. If $a:X\to Y$ and $M:Y\to X$ are Lipschitz maps
through a finite-dimensional real normed space $Y$ and
$\sup_{x\in K_{\rm box}}\norm{M(a(x))-x}\le\eps$, then
\begin{equation}\label{gammabound}
 \Lip(a)\,\Lip(M)\ge\frac{\sqrt{n(\eps)}}{2C_1}.
\end{equation}
Hence $\bar\delta_{k,\gamma}(K_{\rm box})\ge2^{-4C_1^2\gamma^4-3}$ for
every $k$.
\item[\textup{(b)}] $\bar\delta_{2m,\gamma}(K_{\rm box})\le2^{-m}$ for
$m=\lfloor\gamma^4\rfloor$, with a real-linear encoder and decoder.
\item[\textup{(c)}] $\delta^*_{2m,1}(K_{\rm box})\le2^{-m}$ for every
$m\ge1$.
\item[\textup{(d)}] $\bar\delta_{N,1}(K_{\rm pts})\le b_{N+1}$ for every
$N\ge1$.
\end{enumerate}
\end{proposition}

\begin{proof}
(a) A finite-dimensional code need not give a finite-dimensional
range. We give the decoder approximation needed here for arbitrary
$X$ (compare \cite[Lemma~2.5]{CDPW} for separable spaces).
On $a(K_{\rm box})$ approximate $M$
within $\theta>0$ by $\ov M$ of finite-dimensional range with
$\Lip(\ov M)\le\Lip(M)+\theta$.
Multiply $M-M(0)$ by a cut-off in $[0,1]$ which
is one on a ball containing the code image and decreases to zero
with small slope $\delta$ in $\log(1+\norm y)$. This increases the
Lipschitz constant by at most $\delta\Lip(M)$, since for $\norm x\le\norm y$,
$(1+\norm x)\log((1+\norm y)/(1+\norm x))\le\norm{y-x}$.
Call the product $N$. Convolution with a Lipschitz probability density
$k$ supported near zero moves $N$ uniformly little and preserves its
Lipschitz bound. For a fine finite Borel partition $(Q_i)$ of the support of $N$,
choose $y_i\in Q_i$ and put
\[
 \ov M(y)=M(0)+\sum_i N(y_i)\int_{Q_i}k(y-z)\,dz .
\]
Replacing $N$ by the simple function \emph{before} convolution, with
$L^1$ error $\alpha$, costs at most $\alpha\norm k_\infty$ in supremum
norm and $\alpha\Lip(k)$ in Lipschitz seminorm. Choose $\alpha$ last.

Assume $n=n(\eps)>0$. Apply \eqref{boxdiff} to $\ov M\circ a$ with
error $\eps+\theta$. Since $b_j\ge b_n\ge2\eps$ for $j\le n$,
\eqref{profile} gives
\[
 \Big(\frac12-\frac\theta{b_n}\Big)\sqrt n\le C_1\Lip(a)(\Lip(M)+\theta).
\]
Let $\theta\downarrow0$. At $\eps=2^{-4C_1^2\gamma^4-3}$ we have
$n(\eps)>4C_1^2\gamma^4$, so \eqref{gammabound} forbids
$\Lip(a),\Lip(M)\le\gamma$.

(b) The truncation $T_m$ in Theorem~\ref{box}(a) maps $X$ into
$Y_m=\operatorname{span}_{\C}\{u_1,\ldots,u_m\}$, of real dimension $2m$,
with norm at most $\sqrt m\le\gamma^2$ and error at most $2^{-m}$ on the
box. Take $a=T_m/\gamma$ and $M$ equal to $\gamma$ times the inclusion.

(c) On the box $T_m$ is $1$-Lipschitz, since
$\norm{\sum_jc_ju_j}=\sum_j|c_j|$. Use the inclusion as decoder.

(d) Use $F_N$ and the inclusion of its real span.
\end{proof}

Parts (a) and (b) give
\[
 2^{-4C_1^2\gamma^4-3}\le\inf_{k\ge1}\bar\delta_{k,\gamma}(K_{\rm box})
 \le2^{1-\gamma^4}.
\]
Even after optimising the code dimension, the exponent has order
$\gamma^4$. Where does the cost arise? Truncation to $Y_m$ is
$1$-Lipschitz on the box. Every Lipschitz extension $A:X\to Y_m$ fixes the first
$m$-coordinate box. Apply \eqref{boxdiff} with zero error and then
\eqref{profile} to get $\Lip(A)\ge\sqrt m/C_1$. The sign operator
extends it with norm at most $\sqrt m$.

For the points, (d) gives arbitrarily small error with $\gamma=1$.
In separable spaces $\bar\delta_{k,\gamma}(K)\to0$ for every compact
$K$ exactly when the space has the BAP with constant $\gamma^2$
\cite[Theorem~2.4]{CDPW}. Here $X$ is nonseparable.

\subsection*{What kind of estimate is Proposition~\ref{test}?}
Let $G_1F=(\E[\ov{W_j(1)}F])_{j\le n}$ be the first-chaos map from $\HH$
to $\ell^2_n$. For an operator $T$ from a Banach space $E$ to $\ell^2_n$
let $\iota(T)$ be its integral norm: the norm of the functional
$\sum_ix_i\otimes y_i\mapsto\sum_i Tx_i\cdot y_i$ on the injective
tensor product of $E$ and $\ell^2_n$.

Part (a) is standard tensor duality. It lets us use the simultaneous
estimate to bound the cost of lifting the Paley map in (d).

\goodbreak
\begin{proposition}\label{forms}
Let $n\ge1$.
\begin{enumerate}
\item[\textup{(a)}] The estimate \eqref{operator} for all contractions
$S:A\to\HH$ is equivalent to
\[
 \iota(G_1S)\le C_2\norm S\qquad
 \text{for every bounded $S:A\to\HH$.}
\]
\item[\textup{(b)}] \emph{Dropping holomorphy in the target.}
There are a unital homomorphism $S:A\to L^\infty(\Omega)$ of norm one and
$p\in A^n$ with $\sup_\T\sum_j|p_j|^2=1$ and
$\Re\sum_j\E[\ov{W_j(1)}S(p_j)]\ge\frac34\sqrt n$.
\item[\textup{(c)}] \emph{Letting the dimension grow.} For the ball
algebra $A(B_n)$ of the Euclidean unit ball of $\C^n$ there is a unital
homomorphism $S:A(B_n)\to\HH$ of norm one with
$\Re\sum_j\E[\ov{W_j(1)}S(z_j)]\ge\frac12\sqrt n$, although
$\sum_j|z_j|^2\le1$ on the ball.
\item[\textup{(d)}] \emph{Lifting the Paley projection.} Let
$P_nf=(\hat f(2^k))_{k=1}^n$ for $f\in A$. Every operator $S:A\to\HH$
with $G_1S=P_n$ has $\norm S\ge\sqrt n/C_2$.
\end{enumerate}
\end{proposition}

\begin{proof}
(a) Every tensor has the form $\sum_jp_j\otimes e_j$. Its injective norm
is $\sup_\T(\sum_j|p_j|^2)^{1/2}$ since $A\subset C(\T)$ isometrically.
The pairing with $G_1S$ is exactly the sum in \eqref{operator}.

(b) Write $Z_j=W_j(1)$. Set $\theta_{n+1}=1$ and work backwards:
choose the $256$th root $\theta_j$ of $\theta_{j+1}$ nearest to the phase
of $Z_j$, breaking ties measurably and taking phase one at zero. Then
$\Re(\ov{Z_j}\theta_j)\ge(31/32)|Z_j|$, since the angle is at most
$\pi/256$. Take $Sf=f(\theta_1)$ and $p_j(z)=n^{-1/2}z^{256^{j-1}}$.
Now $S(p_j)=\theta_j/\sqrt n$ and $\E|Z_j|=\sqrt\pi/2$.

(c) Complete $|Z_j|^2$ to $F_j\in\HH^2$ with $\Re F_j=|Z_j|^2$ and
$\E F_j=1$ as in \S\ref{sec:kernel}. The product rule gives
$\E F_j^2=1$, hence $\E|F_j|^2=2\E|Z_j|^4-1=3$. Put
$Y_j=\frac34 Z_j e^{-F_j/8}$. By \S\ref{sec:kernel} the exponential
belongs to $\HH$ and $Y_j\in\HH^2$. In fact $Y_j\in\HH$ since
$\max_{t\ge0}\frac34 t e^{-t^2/8}<1$. As $|1-e^{-F_j/8}|\le|F_j|/8$,
\[
 \Re\E[\ov{Z_j}Y_j]\ge
 \tfrac34\big(1-\tfrac18\norm{|Z_j|^2}_2\norm{F_j}_2\big)
 =\tfrac34(1-\sqrt6/8)>\tfrac12 .
\]
Take $Sf=f(Y/\sqrt n)$. Polynomials are dense in the ball algebra and
$\HH$ is a closed subalgebra of $L^\infty$, so this works for all $f$.

(d) The pairing of $P_n$ with $\sum_kz^{2^k}\otimes e_k$ is $n$ and the
norm of this tensor is $\sqrt n$. So $\iota(P_n)\ge\sqrt n$; apply (a).
\end{proof}

Parts (b) and (c) attain the order $\sqrt n$ of \S\ref{sec:test}.
In (c) the ball dimension increases with the Brownian dimension.
The question for a fixed ball of dimension greater than one remains open.

Paley's inequality \cite{Pe} gives $\norm{P_nf}_2\le\sqrt6\,\norm f_1$.
Here is the constant. Factor $f=gh$ in $A$ with $\norm g_2\norm h_2$
arbitrarily close to $\norm f_1$ by taking $h=e^p$, $\Re p$ a trigonometric
approximation to $\frac12\log(|f|+\eps)$ from above, $p$ analytic.
Split the convolution for $\hat f(2M)$ at index $M$ of $g$.
Cauchy--Schwarz uses $[M,2M]$ of $h$ and $(M,2M]$ of $g$ in the two
halves. Over dyadic $M$ the overlap multiplicities are two and one,
so squaring and summing costs $2(2+1)=6$. Sum Paley's inequality over
any finite list and bound the integral by the supremum. As point
evaluations have norm one, $P_n$ has $1$-summing norm at most $\sqrt6$
while its integral norm is at least $\sqrt n$.

\subsection*{Interpolation of compactness}
For $s=0,1$ let $FL^\infty_s$ consist of $(e^{-sk}\hat f(k))_{k\in\Z}$,
$f\in L^\infty(\T)$, with norm $\norm f_\infty$ \cite{CJ}. A \emph{couple
map} $P$ acts linearly on their sum and boundedly on each space with
norm $\norm P_s$. Put $a(f)=(\hat f(-k))_{k\in\Z}$ for $f\in X$, using
boundary values, and $w_j=a(u_j)$.

\begin{proposition}\label{caest}
Every couple map $P$ of finite rank on $FL^\infty_0$ satisfies
\begin{equation}\label{caineq}
 \left(\sum_{j\ge1}(1-\norm{Pw_j-w_j}_0)_+^2\right)^{1/2}
 \le C_1\norm P_0 .
\end{equation}
In particular, accuracy $0\le\eps<1$ on $w_1,\ldots,w_n$ at the first
end costs at least $(1-\eps)\sqrt n/C_1$ there, however large $\norm P_1$ is.

Conversely, for each $n$-dimensional $L\subset X$ and $\eta>0$ there
is a couple map of finite rank on the sum such that
\[
 P|_{a(L)}=I,\qquad \norm P_0\le1+2\sqrt n+\eta,\qquad
 \norm P_1\le1+\eta .
\]
Yet for each $0<c<1$ there is a norm-compact $K'\subset B_X$ such that
every couple map of finite rank at the first end satisfies
$\sup_{f\in K'}\norm{Pa(f)-a(f)}_0\ge c$.
\end{proposition}

\begin{proof}
At the two ends $a(f)$ represents $f(\bar\xi)$ and $f(e^{-1}\bar\xi)$,
respectively. Thus it lies in the intersection $\Delta$, with
$\norm{a(f)}_0=\norm f$ and $\norm{a(f)}_1\le\norm f$.
We first construct a contraction back from $(\Delta,\norm{\cdot}_0)$ to
$X$ that recovers our list and a whole copy of $X$.

For $\lambda\in\Delta$ reflect the Poisson extension of its first
boundary function:
\begin{equation}\label{posmodes}
 F_\lambda(z)=\sum_{k\ge0}\lambda_{-k}z^k+
                  \sum_{k\ge1}\lambda_k\bar z^k,\qquad
 |F_\lambda(z)|\le\norm\lambda_0 \quad(z\in\D).
\end{equation}
The second end gives $|\lambda_k|\le e^{-k}\norm\lambda_1$ for $k>0$.
So the second series extends continuously to $\ov\D$ and the first
belongs to $X$. Subtracting the second series could cost us its norm.
Instead we let it become a constant.

Choose a single subsequence $r_i$ with $u_j\circ\psi_{r_i}\to u_j$
locally uniformly for every $j$, using the list itself as the target
in \S\ref{sec:test}. With a free ultrafilter $\mathcal U$ set
\[
 (\Lambda\lambda)(z)=\lim_{i\to\mathcal U}F_\lambda(\psi_{r_i}(z)).
\]
Since $\psi_r(z)\to-1$, the second series tends to
$\sum_{k\ge1}(-1)^k\lambda_k$. The first has a holomorphic ultralimit
by Montel's theorem. Hence $\Lambda$ takes values in $X$ and is a
linear contraction by \eqref{posmodes}. As $F_{w_j}=u_j$, we get
$\Lambda w_j=u_j$ for every $j$.

Now $Pa(X)\subset\Delta$, so $T=\Lambda Pa$ has finite rank,
$\norm T\le\norm P_0$ and $\norm{Tu_j-u_j}\le\norm{Pw_j-w_j}_0$.
Apply \eqref{profile}.

To see the compact obstruction, repeat the same $f$ at every scale:
$Jf=\sum_r h_r\cdot(f\circ\psi_r^{-1})$. As in \S\ref{sec:test},
$J$ is a contraction and $Jf\circ\psi_r\to f$ locally uniformly.
Hence $\Lambda aJ=I$. Take $K'=J(K)$ with $K$ from
Theorem~\ref{compact}. Apply that theorem to the finite-rank operator
$\Lambda PaJ$ and use $\norm{\Lambda PaJf-f}\le\norm{PaJf-aJf}_0$.
The set $a(K')$ is compact even in the maximum of the two norms.

For the upper bound we first recover $L$ using only finitely many
Fourier coefficients. Fix $0<\delta<1/2$. For each unit vector
$f\in L$ choose $z\in\D$ with $|f(z)|>1-\delta$. Truncate
\eqref{posmodes} at this point so that the discarded terms have sum
of moduli at most $\delta\norm\lambda_0$; this is possible since
$|\lambda_k|\le\norm\lambda_0$. The resulting sample has first norm
at most $1+\delta$, is bounded at the second end and exceeds $1-2\delta$
in modulus on $a(f)$. Compactness of the unit sphere gives a finite
family of such samples. Write $\Phi$ for their joint map into
$\ell^\infty_m$. Then $\norm{\Phi a(f)}\ge(1-2\delta)\norm f$ on $L$.
Project onto $\Phi a(L)$ by Kadets--Snobar and invert $\Phi a|_L$
there. This gives $Q:\ell^\infty_m\to L$. Then $R=Q\Phi$ satisfies
\[
 Ra|_L=I,\qquad \norm{R_0}\le b\sqrt n,\qquad
 \norm{R_1}=M<\infty,\qquad b=\frac{1+\delta}{1-2\delta}.
\]

Given $\gamma>0$, choose a finite-rank multiplier $S$ with both norms at most
$1+\gamma$ and $\norm{(I-S)a(f)}_1\le\gamma\norm f$ for all $f\in X$.
Indeed, the Poisson multiplier $r^{|k|}$ contracts both ends, and its
error on $a(f)$ at the second end is at most
$\norm f\sum_{k\ge0}(1-r^k)e^{-k}$. Choose $r<1$ close to one, then
truncate to $|k|<N$. The tail costs at most
$2\sum_{k\ge N}r^k$ at either end. Set
\[
 P=S+(I-S)aR .
\]
This fixes $a(L)$ and has finite rank on the sum. Its norms are at
most $1+\gamma+(2+\gamma)b\sqrt n$ and $1+\gamma+\gamma M$.
Choose $\delta$ small enough first, then $\gamma$ small enough for
these bounds to give the assertion. Taking $L$ spanned by the first
$n$ functions and $\eta=C-3$ fixes $w_1,\ldots,w_n$ with both norms
at most $C\sqrt n$ for any $C>3$ and $n\ge1$.
\end{proof}

\goodbreak
Calder\'on's approximation hypothesis \cite[\S9.6]{Ca} asks for
a net of couple maps uniformly bounded at both ends, of finite rank at
the first and converging strongly to the identity there. For maps into
such a couple, compactness at the first end and boundedness at the second
imply compactness on the complex interpolation spaces for $0<\theta<1$
\cite[\S\S9.6, 29.6]{Ca}. Cwikel and Janson
\cite[Theorem~14 and Remark~15]{CJ} proved this conclusion for
$(FL^\infty_0,FL^\infty_1)$. Yet by Proposition~\ref{caest} the
approximation hypothesis fails for this couple even if only the first
norms are bounded uniformly. Each map must still be bounded on the
second space. Convergence on the list alone would eventually make
the first $n$ errors smaller than $1/2$, forcing
$\norm P_0\ge\sqrt n/(2C_1)$ for arbitrarily large $n$.

\subsection*{Two questions}
Does \eqref{profile} hold with the same $C_1$ for all compact operators on $X$?
Equivalently, does $\norm{G(T)}_2\le C_1\norm T$ hold for them?
Indeed, right composition with $D$ and scalar multiplication in
\S\ref{sec:test} preserve compactness.

For which uniform algebras $U$ is $\iota(G_1S)\le C_U\norm S$ for every
$S:U\to\HH$, uniformly in $n$? In particular, does a constant depending
on $d$ suffice for the ball algebra in fixed dimension $d>1$?

\smallskip
\noindent\textit{Formalisation.} The Lean~4 companion covers all sixteen
numbered results, both proofs of Theorem~\ref{compact} and the comparison
in \S\ref{sec:compact} with its tree averages and radial Taylor tests.
The proof map documents the six kernel checks run with \texttt{-{}-paranoid}.
Cited background, attributions and the two open questions lie outside these proofs.

\smallskip
\noindent\textit{Acknowledgement.} AI tools helped develop, formalise and present the proof.

\end{document}